\documentclass[11pt,reqno]{amsart}

\usepackage[T1]{fontenc}
\usepackage{mathtools}
\usepackage{amsmath, amsthm, amssymb}
\usepackage{hyperref}
\usepackage[margin=3cm]{geometry}
\usepackage{mathpazo}
\usepackage{tikz}
\usepackage{cleveref}
\usepackage{setspace}

\newtheorem{thm}{Theorem}[section]
\newtheorem{prop}[thm]{Proposition}
\newtheorem{lem}[thm]{Lemma}
\newtheorem{cor}[thm]{Corollary}
\theoremstyle{definition}

\newtheorem{exam}[thm]{Example}
\newtheorem{rmk}[thm]{Remark}

\numberwithin{equation}{section}

\crefname{thm}{Theorem}{Theorems}
\crefname{prop}{Proposition}{Propositions}
\crefname{lem}{Lemma}{Lemmas}
\crefname{cor}{Corollary}{Corollaries}
\crefname{defn}{Definition}{Definitions}
\crefname{exam}{Example}{Examples}
\crefname{rmk}{Remark}{Remarks}
\AddToHook{env/prop/begin}{\crefalias{thm}{prop}}
\AddToHook{env/lem/begin}{\crefalias{thm}{lem}}
\AddToHook{env/cor/begin}{\crefalias{thm}{cor}}
\AddToHook{env/defn/begin}{\crefalias{thm}{defn}}
\AddToHook{env/exam/begin}{\crefalias{thm}{exam}}
\AddToHook{env/rmk/begin}{\crefalias{thm}{rmk}}

\newcommand\area{\operatorname{area}}
\newcommand\dinv{\operatorname{dinv}}
\newcommand\inv{\operatorname{inv}}
\newcommand\arm{\operatorname{arm}}
\newcommand\leg{\operatorname{leg}}
\newcommand\gauss[2]{\genfrac{[}{]}{0pt}{}{#1}{#2}}
\newcommand\Dyck{\mathcal{D}}
\newcommand\cE{\mathcal{E}}
\newcommand\cH{\mathcal{H}}
\newcommand\bB{\overline{B}}
\newcommand\qand{\quad\text{and}\quad}

\title[The Garsia--Haiman formula by partial fractions]{An elementary proof of the Garsia--Haiman formula for the $(q,t)$-Catalan polynomial}
\author[J. Baek]{Jineon Baek}
\address{June E Huh Center for Mathematical Challenges,\newline Korea Institute for Advanced Study (KIAS), Korea}
\email{jineon.kias@gmail.com}

\author[B.-H. Hwang]{Byung-Hak Hwang}
\address{Center for AI and Natural Sciences, Korea Institute for Advanced Study (KIAS), Korea}
\email{bhwang@kias.re.kr}

\author[J. La]{Joonhyun La}
\address{School of Mathematics, Korea Institute for Advanced Study (KIAS), Korea}
\email{joonhyun@kias.re.kr}

\author[H. Yang]{Hongseok Yang}
\address{School of Computational Sciences, Korea Institute for Advanced Study (KIAS), Korea}
\email{hongseokyang@kias.re.kr}

\date{\today}

\begin{document}

\begin{abstract}
  The Garsia--Haiman formula expresses the $(q,t)$-Catalan polynomial
  $C_n(q,t)$, the generating function of Dyck paths by area and dinv, as a sum of
  rational functions over the partitions of $n$. Garsia and Haglund proved it
  using Macdonald polynomials. We give a proof by partial fractions in one
  auxiliary variable and two symmetrization identities, without Macdonald
  polynomials or plethystic calculus. The formula implies
  $C_n(q,t)=C_n(t,q)$. The auxiliary variable gives a refinement
  of $C_n(q,t)$ with the same symmetry. We relate this refinement by a bijection
  to a formula of D'Adderio, Iraci and Vanden Wyngaerd for Dyck paths with a
  set of marked valleys, called zero valleys. We also describe the refinement
  by partitions with selected corners.
\end{abstract}

\maketitle
\enlargethispage{3pt}

\section{Introduction}\label{sec:intro}

A Dyck path of semilength $n$ is recorded by its \emph{area word}
$\gamma=(\gamma_1,\ldots,\gamma_n)$, where $\gamma_i$ is the number of full
cells between the path and the diagonal in the row of the $i$th north step.
The area words are the sequences of nonnegative integers with $\gamma_1=0$ and
$\gamma_{i+1}\le\gamma_i+1$. We write $\Dyck_n$ for this set. Let
\[
  \area(\gamma)=\sum_{i=1}^n\gamma_i,\qquad
  \dinv(\gamma)=\#\{(i,j): i<j,\ \gamma_i-\gamma_j\in\{0,1\}\},
\]
and
\[
  C_n(q,t)=\sum_{\gamma\in\Dyck_n}q^{\area(\gamma)}t^{\dinv(\gamma)}.
\]
For example, $\Dyck_2=\{00,01\}$ and $C_2(q,t)=t+q$.

Let $\lambda$ be a partition of $n$, drawn as a diagram of cells in English
notation. The cell $d=(i,j)$ in row $i$ and column $j$ has \emph{weight}
$w_d=q^{j-1}t^{i-1}$, and $\arm(d)$ and $\leg(d)$ denote its arm and leg (see
\Cref{sec:partitions}). Put
\[
  T_\lambda=\prod_{d\in\lambda}w_d,\qquad B_\lambda=\sum_{d\in\lambda}w_d,\qquad
  \Pi_\lambda=\prod_{d\in\lambda,\,d\ne(1,1)}(1-w_d),
\]
and
\begin{equation}\label{eq:GHsummand}
  W_\lambda(q,t)=\frac{T_\lambda^{2}\,(1-q)(1-t)\,\Pi_\lambda B_\lambda}
  {\prod_{d\in\lambda}(q^{\arm(d)}-t^{\leg(d)+1})(t^{\leg(d)}-q^{\arm(d)+1})}.
\end{equation}
Garsia and Haiman~\cite{GH96} introduced the $(q,t)$-Catalan number as the
sum of the rational functions $W_\lambda(q,t)$ over the partitions $\lambda$
of $n$. Haiman proved that this sum is a polynomial with nonnegative integer
coefficients~\cite{Hai02}. Haglund conjectured that it is the generating
function of Dyck paths by area and his bounce statistic~\cite{Hag03}, and
Garsia and Haglund proved this conjecture~\cite{GH01,GH02}. Haglund's zeta map sends the statistics
$(\area,\dinv)$ to $(\mathrm{bounce},\area)$, so the sum is also the generating
function of Dyck paths by $\dinv$ and
$\area$~\cite[Corollary~3.16.1]{Hag08}:\footnote{In~\cite{Hag08}, $q$ marks $\dinv$,
so our $C_n(q,t)$ is Haglund's $C_n(t,q)$.}
\[
  \sum_{\lambda\vdash n}W_\lambda(q,t)= C_n(t,q).
\]
Exchanging $q$ and $t$ in
$W_\lambda$ gives $W_{\lambda'}$, where $\lambda'$ is the conjugate partition
(\Cref{lem:hookterms}), so the sum is unchanged by this exchange. Thus,
\begin{equation}\label{eq:GH}
  C_n(q,t)=\sum_{\lambda\vdash n}W_\lambda(q,t),
\end{equation}
which we call the \emph{Garsia--Haiman formula}.

Since the right side of~\eqref{eq:GH} is unchanged when $q$ and $t$ are
exchanged, the formula implies $C_n(q,t)=C_n(t,q)$. Finding a bijection of
$\Dyck_n$ that exchanges $\area$ and $\dinv$ was a long-standing open problem.
Haglund posed it for $\area$ and
$\mathrm{bounce}$~\cite[Open Problem~3.11]{Hag08}, which is an equivalent
problem by the zeta map. Lee, Li and Loehr proved the symmetry combinatorially
for the terms of total degree at least $\binom n2-9$~\cite{LLL18}, and Han,
Lee, Li and Loehr extended this to the terms of total degree at least
$\binom n2-11$~\cite{HLLL20}. Ayyer and Sundaravaradan gave a bijection
between two exponentially large subsets of $\Dyck_n$ that exchanges $\area$
and $\mathrm{bounce}$~\cite{AS25}. Hawkes constructed an involution exchanging
$\area$ and $\dinv$ on the paths with
$\binom n2-\area-\dinv\le\min(\area,\dinv)$, and another on the paths with
$\binom n2-\area-\dinv\le 2n-8$~\cite{Haw26}. Very
recently, Hawkes solved the problem by constructing, for every $n$, an
involution of $\Dyck_n$ that exchanges $\area$ and $\dinv$~\cite{Haw26c}. For
$n\le4$, Lee, Li and Loehr proved the analogue of~\eqref{eq:GH} for the higher
$(q,t)$-Catalan polynomials and gave a bijective proof of their
symmetry~\cite{LLL14}. From the proof given here, the companion
paper~\cite{Bij} constructs a bijection of $\Dyck_n$ that exchanges $\area$
and $\dinv$, and a bijection with the same property on the Dyck paths with
zero valleys of D'Adderio, Iraci and Vanden Wyngaerd~\cite{DIV19}, which are
Dyck paths with a set of marked valleys and a $\dinv$ that depends on the
marking (\Cref{sec:valleys}).

Garsia and Haglund split the sum of the $W_\lambda$ into pieces defined in
terms of Macdonald polynomials and proved a recursion for these pieces. The
corresponding generating functions of Dyck paths satisfy the same recursion.
Haglund, Morse and Zabrocki conjectured a refinement of~\eqref{eq:GH} in which
the Dyck paths are grouped by the composition that records their returns to
the diagonal; it is a special case of their compositional shuffle
conjecture~\cite{HMZ12}. Garsia, Xin and Zabrocki proved this
refinement~\cite{GXZ12}, using a recursion on Dyck paths that Hicks proved
bijectively~\cite{Hic12}. This gives another proof of~\eqref{eq:GH}, one that
uses Hall--Littlewood operators, the operator $\nabla$ and plethystic
calculus.

In this paper we define pieces of the right side of~\eqref{eq:GH} directly and
prove that they satisfy the recursion of the generating functions of Dyck
paths (\Cref{lem:zeros}). They coincide with the pieces of Garsia and
Haglund (\Cref{rmk:macdonald}). The proof uses no identity for Macdonald
polynomials, works with $\dinv$ directly and does not use the zeta map. It
gives the following refinement of~\eqref{eq:GH}. For
$\gamma\in\Dyck_n$ and $h\ge0$ let $\alpha_h(\gamma)$ be the number of letters
of $\gamma$ equal to $h$. We use $(u;t)_j=\prod_{i=0}^{j-1}(1-ut^i)$ and put
\[
  D_\lambda(x)=\prod_{d\in\lambda}(1-xw_d).
\]

\begin{thm}\label{thm:main}
  For every $n\ge1$,
  \begin{equation}\label{eq:main}
    \sum_{\gamma\in\Dyck_n}q^{\area(\gamma)}t^{\dinv(\gamma)}
    \prod_{h\ge0}\frac{1}{(xq^h;t)_{\alpha_h(\gamma)+\alpha_{h+1}(\gamma)}}
    =\sum_{\lambda\vdash n}\frac{W_\lambda(q,t)}{D_\lambda(x)}.
  \end{equation}
\end{thm}

Only finitely many factors on the left differ from $1$. We write
$C_n(q,t;x)$ for the left side of~\eqref{eq:main}. It is a rational function
of $x$ with $C_n(q,t;0)=C_n(q,t)$, and its coefficients as a power series in
$x$ are polynomials in $q$ and $t$. We prove \Cref{thm:main} in
\Cref{sec:mainproof}.

\begin{exam}\label{ex:n2}
  For $n=2$, the words $00$ and $01$ contribute $t/((1-x)(1-tx))$ and
  $q/((1-x)(1-tx)(1-qx))$. The partitions $(2)$ and $(1,1)$ have
  $W_{(2)}=q^2/(q-t)$ and $W_{(1,1)}=t^2/(t-q)$. Both sides of~\eqref{eq:main}
  equal
  \[
    \frac{q+t-qtx}{(1-x)(1-qx)(1-tx)},
  \]
  which is symmetric in $q$ and $t$.
\end{exam}

\begin{cor}\label{cor:main}
  For every $n\ge1$, $C_n(q,t)=\sum_{\lambda\vdash n}W_\lambda(q,t)$ and
  $C_n(q,t;x)=C_n(t,q;x)$. In particular $C_n(q,t)=C_n(t,q)$.
\end{cor}

\begin{proof}
  The first identity is \Cref{thm:main} at $x=0$. By \Cref{lem:hookterms},
  exchanging $q$ and $t$ maps $W_\lambda(q,t)/D_\lambda(x)$ to
  $W_{\lambda'}(q,t)/D_{\lambda'}(x)$. Hence the right side of~\eqref{eq:main} is
  symmetric in $q$ and $t$, and so is $C_n(q,t;x)$.
\end{proof}

\begin{rmk}\label{rmk:delta}
  \Cref{thm:main} also follows from results proved with Macdonald polynomials.
  The coefficient of $x^k$ on the right side of~\eqref{eq:main} is
  $\sum_{\lambda\vdash n}W_\lambda h_k(w_d:d\in\lambda)$, where $h_k$ is the
  complete homogeneous symmetric polynomial. In terms of Macdonald polynomials it
  equals $\langle\Delta_{h_k}\nabla e_n,e_n\rangle$
  (see~\cite[(2.44), (2.64), (4.48)]{Hag08}). Zabrocki proved a combinatorial formula for
  $\langle\Delta_{h_k}\nabla C_\alpha,e_n\rangle$, where $C_\alpha$ is the
  symmetric function of Haglund, Morse and Zabrocki for a composition $\alpha$
  of $n$~\cite{Zab19}. Summing over $\alpha$ and using
  $e_n=\sum_\alpha C_\alpha$~\cite{HMZ12} gives a formula for
  $\langle\Delta_{h_k}\nabla e_n,e_n\rangle$. D'Adderio, Iraci and
  Vanden Wyngaerd proved the Schr\"oder case of the generalized Delta conjecture
  of Haglund, Remmel and Wilson~\cite{HRW18}. A special case of their result
  expresses $\langle\Delta_{h_k}\nabla e_n,e_n\rangle$ as a sum over Dyck paths
  of size $n+k$ with $k$ zero valleys~\cite[Theorems~3.7 and~4.7]{DIV19}. In
  \Cref{sec:valleys} we give a weight-preserving bijection between these
  paths and the terms of the coefficient of $x^k$ on the left side
  of~\eqref{eq:main} (\Cref{prop:valleys}). Together with the identities above,
  it implies \Cref{thm:main}. This remark and \Cref{rmk:macdonald} are not used
  in the proofs.
\end{rmk}

\Cref{cor:corners} describes the coefficients of $C_n(q,t;x)$ by partitions
with selected corners. The cells above a Dyck path $\gamma$ of semilength $N$ inside the
staircase $\{(i,j):i,j\ge1,\ i+j\le N\}$ form a partition $\lambda$. Call a cell of a partition
\emph{eligible} if its arm minus its leg is $0$ or $1$. For a set $S$ of $k$
removable corners of $\lambda$, give the pair $(\lambda,S)$ the weight
$q^{\area(\gamma)}t^b$, where $b$ is the number of cells that
are eligible in $\lambda\setminus U$ for every $U\subseteq S$. For $N=n+k$, the
sum of these weights is the coefficient of $x^k$ in $C_n(q,t;x)$. At $q=t=1$
this coefficient equals $\frac1n\binom{n+k-1}k\binom{2n+k}{n-1}$
(\Cref{cor:qt1}).

\subsection*{Outline of the proof}
We refine both sides of~\eqref{eq:main} by an integer $r$. On the left, $r$ is
the number of zeros of $\gamma$, and removing the zeros of an area word gives a
recursion in $r$ (\Cref{lem:zeros}). On the right, we split each summand
$W_\lambda/D_\lambda(x)$ into $\ell(\lambda)$ pieces (\Cref{sec:boundary}).
\Cref{prop:hookrec} states that the pieces satisfy the same recursion, and
\Cref{thm:main} follows by induction on the size.

To prove \Cref{prop:hookrec}, we write the right side of the recursion, a
rational function of $x$, as a linear combination of the functions
$1/D_\lambda(x)$. Repeated partial fractions in $x$ give such an expansion, with
one term for each way of adding a vertical strip to a partition
(\Cref{sec:strips}). The coefficient of a term is a product of partial
fraction coefficients. An identity for partitions that differ in one cell
(\Cref{sec:onecell}) turns this product into a product of explicit factors.
Two symmetrization identities (\Cref{sec:identities}) then sum these
products, and the sums are the coefficients of the pieces (\Cref{sec:proof}).

\section{Two symmetrization identities}\label{sec:identities}

This section proves two symmetrization identities for rational functions of
indeterminates $z_1,z_2,\ldots$ and $p$. Partitions and paths do not appear.
Write $(u;p)_j=\prod_{i=0}^{j-1}(1-up^i)$, so that $(u;p)_0=1$.

The first identity, a sum over permutations, is classical. We include
its short proof because the proof of \Cref{lem:subset}, a sum over subsets,
begins in the same way.

\begin{lem}[{\cite[Chapter~III, (1.4)]{Mac95}}]\label{lem:perm}
  Let $z_1,\ldots,z_r$ be indeterminates and $\mathfrak S_r$ the symmetric group.
  Then
  \[
    \sum_{\sigma\in\mathfrak S_r}\ \prod_{1\le k<k'\le r}
    \frac{z_{\sigma(k)}-p\,z_{\sigma(k')}}{z_{\sigma(k)}-z_{\sigma(k')}}
    =\prod_{j=1}^r\frac{1-p^j}{1-p}.
  \]
\end{lem}

\begin{proof}
  The sum is symmetric in $z_1,\ldots,z_r$. Its product with
  $\prod_{k<k'}(z_k-z_{k'})$ is therefore an antisymmetric polynomial, hence
  divisible by $\prod_{k<k'}(z_k-z_{k'})$. So the sum is a polynomial. It is
  homogeneous of degree $0$, hence a constant. To compute it, put $z_k=\theta^k$
  and let $\theta\to\infty$. The factor of the pair $(k,k')$ tends to $1$ if
  $\sigma(k)>\sigma(k')$ and to $p$ if $\sigma(k)<\sigma(k')$. The sum of
  $p^{\#\{k<k':\sigma(k)<\sigma(k')\}}$ over $\mathfrak S_r$ is the product on
  the right.
\end{proof}

For a set $I\subseteq\{1,\ldots,\ell\}$ write $I^c$ for its complement and put
\[
  \Phi_I(z)=\prod_{i\in I,\ j\in I^c}\frac{z_j-pz_i}{z_j-z_i},
\]
a rational function of indeterminates $z_1,\ldots,z_\ell$.

\begin{lem}\label{lem:subset}
  For $0\le r\le\ell$ put
  $G_r(z)=\sum_{|I|=r}\prod_{i\in I}(1-z_i)\,\Phi_I(z)$, the sum over the subsets
  $I\subseteq\{1,\ldots,\ell\}$ with $r$ elements. Then, for an indeterminate
  $y$,
  \begin{equation}\label{eq:subset}
    \sum_{r=0}^\ell(-1)^rp^{\binom r2}G_r(z)\,(y;p)_{\ell-r}
    =(-1)^\ell p^{\binom\ell2}\prod_{i=1}^\ell(y-z_i).
  \end{equation}
\end{lem}

\begin{proof}
  As in the proof of \Cref{lem:perm}, $G_r$ is a symmetric polynomial. When
  $z_1\to\infty$ with the other variables fixed, each factor of $\Phi_I$ has a
  finite limit and $1-z_1$ grows linearly. Hence $G_r$ has degree at most $1$ in
  $z_1$, and by symmetry in each variable. Since each $\Phi_I$ is homogeneous of
  degree $0$, $G_r$ has total degree at most $r$.

  Write $f_\ell(y;z)$ and $g_\ell(y;z)$ for the two sides of~\eqref{eq:subset}.
  We use induction on $\ell$. For $\ell=0$ both sides are $1$. Let $\ell\ge1$,
  write $z'=(z_1,\ldots,z_{\ell-1})$ and put $z_\ell=1$. The terms of $G_r$ with
  $\ell\in I$ vanish. If $\ell\notin I$, the factors of $\Phi_I$ with $j=\ell$
  are $(1-pz_i)/(1-z_i)$ for $i\in I$, and the other factors do not change when
  $z'$ is replaced by $pz'$. Hence $G_r(z',1)$ is the polynomial $G_r$ of the
  $\ell-1$ variables $pz'$, which is $0$ for $r=\ell$. Since
  $(y;p)_{\ell-r}=(1-y)(py;p)_{\ell-1-r}$ for $r<\ell$, we get
  \[
    f_\ell(y;z',1)=(1-y)\,f_{\ell-1}(py;pz').
  \]
  Since $\binom{\ell-1}2+\ell-1=\binom\ell2$, also
  $g_\ell(y;z',1)=(1-y)\,g_{\ell-1}(py;pz')$. By induction, $f_\ell-g_\ell$
  vanishes at $z_\ell=1$, and by symmetry at $z_i=1$ for every $i$. It has degree
  at most $1$ in each $z_i$, so $f_\ell-g_\ell=c\prod_i(z_i-1)$ with $c$
  independent of $z$. The coefficient of $z_1\cdots z_\ell$ in $g_\ell$ is
  $p^{\binom\ell2}$. In $f_\ell$ only the term $r=\ell$ has degree $\ell$ in $z$,
  and it is $(-1)^\ell p^{\binom\ell2}\prod_i(1-z_i)$, with the same
  coefficient. Hence $c=0$.
\end{proof}

\begin{exam}\label{ex:subset}
  For $\ell=2$ we have $G_0=1$, $G_2(z)=(1-z_1)(1-z_2)$ and
  \[
    G_1(z)=(1-z_1)\frac{z_2-pz_1}{z_2-z_1}+(1-z_2)\frac{z_1-pz_2}{z_1-z_2}
    =1+p-p(z_1+z_2).
  \]
  The left side of~\eqref{eq:subset} is
  $(1-y)(1-py)-(1-y)G_1(z)+pG_2(z)=p(y-z_1)(y-z_2)$.
\end{exam}

\section{Area words and the recursion for Dyck paths}\label{sec:paths}

This section writes the left side of~\eqref{eq:main} in terms of the numbers of
letters at each height. Removing the zeros then gives the recursion of
\Cref{lem:zeros}.

\subsection{Height data}
Let $\gamma$ be a nonempty area word and $s$ its largest letter. For $h\ge0$ let
$\alpha_h=\alpha_h(\gamma)$ be the number of letters of $\gamma$ equal to $h$.
For $0\le h\le s$, restrict $\gamma$ to its letters equal to $h$ or $h+1$,
subtract $h$ from each of them, and delete the first letter, which is a $0$
since a letter $h$ precedes the first letter $h+1$ of $\gamma$, if there is one. Call the
resulting word $\pi_h$, a word in the letters $0$ and $1$. We call
$(\alpha_0,\ldots,\alpha_s;\pi_0,\ldots,\pi_s)$ the \emph{height data} of
$\gamma$. For a word $\pi$ in the letters $0$ and $1$, $\inv(\pi)$ is the
number of pairs in which a $1$ precedes a $0$.

\begin{lem}\label{lem:height}
  Let $m\ge1$. Height data define a bijection from $\Dyck_m$ to the set of
  families consisting of a composition $(\alpha_0,\ldots,\alpha_s)$ of $m$ with
  positive parts and words $\pi_0,\ldots,\pi_s$, where $\pi_h$ has
  $\alpha_h-1$ letters $0$ and $\alpha_{h+1}$ letters $1$, and
  $\alpha_{s+1}=0$. Moreover
  \[
    \area(\gamma)=\sum_hh\,\alpha_h,\qquad
    \dinv(\gamma)=\sum_h\binom{\alpha_h}{2}+\sum_h\inv(\pi_h).
  \]
\end{lem}

\begin{proof}
  The first occurrence of a letter $h+1$ is preceded by a letter $h$, since the
  letters increase by at most one and $\gamma_1=0$. Hence $\alpha_h>0$ for
  $h\le s$, and the restriction of $\gamma$ to $\{h,h+1\}$ begins with $h$.

  Let $\gamma^{(h)}$ be the restriction of $\gamma$ to the letters at most $h$.
  We claim that in $\gamma^{(h+1)}$ every maximal run of letters $h+1$
  immediately follows a letter $h$. Let $\gamma_j=h+1$ be the first letter of
  the run, and let $i<j$ be the largest index with $\gamma_i\le h+1$. If
  $i<j-1$, then $\gamma_{i+1}>h+1$ forces $\gamma_i\ge h+1$, so the letter
  $\gamma_i=h+1$ precedes the run in $\gamma^{(h+1)}$, against maximality. Hence
  $i=j-1$. Then $\gamma_i\ge h$, and $\gamma_i\ne h+1$ since the run starts at
  $j$. So $\gamma_i=h$. It follows that $\gamma^{(h+1)}$ is obtained from
  $\gamma^{(h)}$ by inserting, immediately after the $k$th letter $h$, the run of
  $1$'s that follows the $k$th $0$ of $0\pi_h$, each $1$ replaced by $h+1$.
  Starting from
  $\gamma^{(0)}=0^{\alpha_0}$, this recovers $\gamma$.

  Conversely, start from any family of the stated form and perform the same
  insertions. By induction on $h$, each $\gamma^{(h+1)}$ is an area word, since
  an inserted run of letters $h+1$ follows a letter $h$ and is followed in
  $\gamma^{(h+1)}$ by a letter at most $h$ or by nothing. Its height data are the
  given ones.

  Since $\alpha_h$ letters equal $h$, the formula for $\area$ holds. A pair
  $i<j$ contributes to $\dinv$ if $\gamma_i=\gamma_j$, which gives
  $\sum_h\binom{\alpha_h}{2}$, or if $\gamma_i=\gamma_j+1=h+1$. The latter pairs
  are the pairs of a $1$ before a $0$ in $0\pi_h$, and the deleted first letter
  is preceded by no letter. They give $\sum_h\inv(\pi_h)$.
\end{proof}

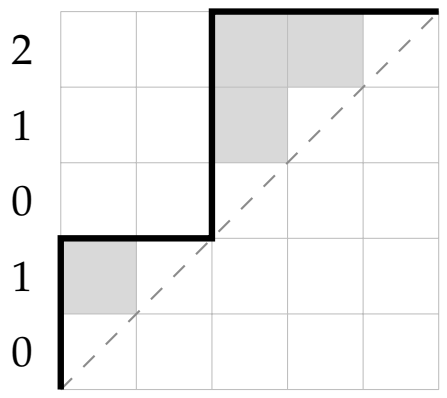
\begin{figure}[htbp]
  \centering
  \begin{tikzpicture}[scale=0.5]
    \begin{scope}[shift={(0.0,0.0)}]
      \fill[black!15] (0,1) rectangle (1,2);
      \fill[black!15] (2,3) rectangle (3,4);
      \fill[black!15] (2,4) rectangle (3,5);
      \fill[black!15] (3,4) rectangle (4,5);
      \draw[black!25,very thin] (0,0) grid (5,5);
      \draw[black!45,dashed] (0,0) -- (5,5);
      \draw[very thick] (0,0) -- (0,1) -- (0,2) -- (2,2) -- (2,3) -- (2,4) -- (2,5) -- (5,5);
      \node[font=\scriptsize,anchor=east] at (-0.1,0.5) {$0$};
      \node[font=\scriptsize,anchor=east] at (-0.1,1.5) {$1$};
      \node[font=\scriptsize,anchor=east] at (-0.1,2.5) {$0$};
      \node[font=\scriptsize,anchor=east] at (-0.1,3.5) {$1$};
      \node[font=\scriptsize,anchor=east] at (-0.1,4.5) {$2$};
    \end{scope}
  \end{tikzpicture}
  \caption{The Dyck path with area word $01012$. The letters of the area word are written to the left of their rows, and the shaded cells give $\area=4$.}\label{fig:height}
\end{figure}

\begin{exam}\label{ex:height}
  For $\gamma=01012$ (\Cref{fig:height}) we have $(\alpha_0,\alpha_1,\alpha_2)=(2,2,1)$ and
  $(\pi_0,\pi_1,\pi_2)=(101,01,\varnothing)$, with $\inv(\pi_h)=1,0,0$. As in
  the proof of \Cref{lem:height}, restoring the first letter gives $0101$ for
  $h=0$ and $001$ for $h=1$. Starting from $00$, insert one $1$ after each $0$
  to get $0101$, then a $2$ after the second $1$. The result is $01012$. Here
  $\area=4$ and $\dinv=3$, as \Cref{lem:height} asserts.
\end{exam}

\subsection{The recursion}
For $1\le r\le m$ let
\[
  C_{m,r}(x)=\sum_{\gamma}q^{\area(\gamma)}t^{\dinv(\gamma)}
  \prod_{h\ge0}\frac{1}{(xq^h;t)_{\alpha_h(\gamma)+\alpha_{h+1}(\gamma)}},
\]
the sum over the words $\gamma\in\Dyck_m$ with exactly $r$ letters $0$. Then
$C_m(q,t;x)=\sum_{r=1}^mC_{m,r}(x)$. For integers $a$ and $b$ with
$0\le b\le a$ the \emph{$t$-binomial coefficient} is
\[
  \gauss ab_t=\frac{(t;t)_a}{(t;t)_b\,(t;t)_{a-b}},
\]
and $\gauss ab_t=0$ otherwise. It is the sum of $t^{\inv(\pi)}$ over the words
$\pi$ with $b$ letters $1$ and $a-b$ letters $0$. For $r,j\ge1$ put
\[
  K_{r,j}(x)=\frac{1}{(x;t)_{r+j}}\gauss{r+j-1}{j}_t.
\]

\begin{lem}\label{lem:zeros}
  Let $m\ge1$. Then $C_{m,m}(x)=t^{\binom m2}/(x;t)_m$, and for $1\le r<m$,
  \begin{equation}\label{eq:zeros}
    C_{m,r}(x)=t^{\binom r2}q^{m-r}\sum_{j=1}^{m-r}K_{r,j}(x)\,C_{m-r,j}(qx).
  \end{equation}
\end{lem}

\begin{proof}
  Fix a composition $(\alpha_0,\ldots,\alpha_s)$ of $m$ with $\alpha_0=r$. By
  \Cref{lem:height}, the words with these numbers $\alpha_h$ correspond to the
  choices of the words $\pi_h$. The sum of $t^{\inv(\pi_h)}$ over these choices
  is $\gauss{\alpha_h+\alpha_{h+1}-1}{\alpha_{h+1}}_t$. Hence these words
  contribute
  \begin{equation}\label{eq:layers}
    \prod_{h=0}^{s}q^{h\alpha_h}t^{\binom{\alpha_h}2}
    \gauss{\alpha_h+\alpha_{h+1}-1}{\alpha_{h+1}}_t
    \frac1{(xq^h;t)_{\alpha_h+\alpha_{h+1}}}
  \end{equation}
  to $C_{m,r}(x)$. If $r=m$, the only composition is $(m)$ and~\eqref{eq:layers}
  is $t^{\binom m2}/(x;t)_m$.

  Let $r<m$, put $j=\alpha_1$ and $\alpha'_h=\alpha_{h+1}$ for $h\ge0$. The
  factor $h=0$ of~\eqref{eq:layers} is $t^{\binom r2}K_{r,j}(x)$. In the factors
  $h\ge1$ we have $q^{h\alpha_h}=q^{\alpha'_{h-1}}q^{(h-1)\alpha'_{h-1}}$ and
  $xq^h=(qx)q^{h-1}$. Since $\sum_h\alpha'_h=m-r$ and $\alpha'_0=j$, these
  factors give $q^{m-r}$ times the term of $(\alpha'_0,\alpha'_1,\ldots)$ in
  $C_{m-r,j}(qx)$. Summing over the compositions proves~\eqref{eq:zeros}.
\end{proof}

At $x=0$, \eqref{eq:zeros} is the recursion of Garsia and
Haglund~\cite{GH01} with $q$ and $t$ interchanged. The pieces $C_{m,r}(x)$ are
not symmetric in $q$ and $t$. For example, by \Cref{ex:n2},
$C_{2,1}(x)=q/((x;t)_2(1-qx))$ and $C_{2,2}(x)=t/(x;t)_2$.

\section{Partitions and the summands \texorpdfstring{$W_\lambda$}{W}}\label{sec:hooks}

This section splits the right side of~\eqref{eq:main} into pieces, states the
recursion they satisfy (\Cref{prop:hookrec}) and deduces \Cref{thm:main} from
it.

\subsection{Partitions}\label{sec:partitions}
A partition $\lambda=(\lambda_1\ge\cdots\ge\lambda_\ell>0)$ has
$\ell=\ell(\lambda)$ parts and size $|\lambda|=\sum_i\lambda_i$. We identify it
with its diagram $\{(i,j):1\le i\le\ell,\ 1\le j\le\lambda_i\}$ and write
$\lambda'$ for the conjugate partition. For a cell $d=(i,j)$ of $\lambda$, the
\emph{arm} is $\arm(d)=\lambda_i-j$ and the \emph{leg} is
$\leg(d)=\lambda'_j-i$. Put
\[
  U_d=q^{-\arm(d)}t^{\leg(d)+1},\qquad V_d=q^{\arm(d)+1}t^{-\leg(d)}.
\]
Besides $w_d$, $T_\lambda$, $B_\lambda$, $\Pi_\lambda$ and $D_\lambda(x)$ from
\Cref{sec:intro}, we use $M=(1-q)(1-t)$ and
\[
  H_\lambda=\prod_{d\in\lambda}(1-U_d)(1-V_d),\qquad
  A_\lambda=\frac{T_\lambda\Pi_\lambda}{H_\lambda}.
\]
No $U_d$ or $V_d$ equals $1$, so $H_\lambda\ne0$. All rational functions are
taken over $\mathbb Q(q,t)$.

\begin{lem}\label{lem:hookterms}
  Let $\lambda$ be a nonempty partition.
  \begin{enumerate}
    \item[(a)] $W_\lambda=MB_\lambda A_\lambda$.
    \item[(b)] Exchanging $q$ and $t$ maps $W_\lambda$ to $W_{\lambda'}$ and
      $D_\lambda(x)$ to $D_{\lambda'}(x)$.
  \end{enumerate}
\end{lem}

\begin{proof}
  (a) In each row, the arms of the cells are the numbers $j-1$ in some order, and
  in each column the same holds for the legs and the numbers $i-1$. Hence
  $\prod_dq^{\arm(d)}t^{\leg(d)}=T_\lambda$. Since
  \[
    (1-U_d)(1-V_d)=q^{-\arm(d)}t^{-\leg(d)}(q^{\arm(d)}-t^{\leg(d)+1})(t^{\leg(d)}-q^{\arm(d)+1}),
  \]
  the denominator of~\eqref{eq:GHsummand} is $T_\lambda H_\lambda$, and (a)
  follows.

  (b) The map $(i,j)\mapsto(j,i)$ is a bijection from $\lambda$ to $\lambda'$
  that exchanges arms and legs. Exchanging $q$ and $t$ maps the weight of $(i,j)$
  in $\lambda$ to the weight of $(j,i)$ in $\lambda'$. It also exchanges the two
  factors in the denominator of~\eqref{eq:GHsummand}. Thus it maps each ingredient
  of $W_\lambda$, and $D_\lambda(x)$, to the same ingredient for $\lambda'$.
\end{proof}

\begin{exam}\label{ex:hooks21}
  For $\lambda=(2,1)$ the cells $(1,1),(1,2),(2,1)$ have weights $1,q,t$, and
  \[
    (U_d)=(t^2/q,\,t,\,t),\qquad (V_d)=(q^2/t,\,q,\,q).
  \]
  So $T_\lambda=qt$, $B_\lambda=1+q+t$, $\Pi_\lambda=M$ and
  \[
    A_{(2,1)}=\frac{qt}{M(1-t^2/q)(1-q^2/t)},\qquad
    W_{(2,1)}=\frac{qt(1+q+t)}{(1-t^2/q)(1-q^2/t)}.
  \]
  For $\lambda=(1)$ we have $A_{(1)}=1/M$ and $W_{(1)}=1$.
\end{exam}

\subsection{Products attached to Laurent polynomials}
Products such as $D_\lambda(x)$ and $H_\lambda$ are determined by the sums
$B_\lambda$ and $\sum_d(U_d+V_d)$, and identities between such sums give
identities between the products. For a Laurent polynomial $f=\sum_un_uu$ in $q$
and $t$ with integer coefficients, where $u$ runs over monomials, and a variable
$y$, put
\[
  \cE_y(f)=\prod_u(1-yu)^{n_u}.
\]
Then $\cE_y(f+g)=\cE_y(f)\cE_y(g)$, and $\cE_y(uf)=\cE_{uy}(f)$ for a monomial
$u$. For example $D_\lambda(x)=\cE_x(B_\lambda)$ and
$(x;t)_j=\cE_x(1+t+\cdots+t^{j-1})$. We put
\[
  J_\lambda(x)=\cE_x(MB_\lambda)=\frac{D_\lambda(x)D_\lambda(qtx)}{D_\lambda(qx)D_\lambda(tx)}.
\]
A cell $d\notin\lambda$ is \emph{addable} if $\lambda\cup\{d\}$ is a
partition, and a cell $d\in\lambda$ is \emph{removable}, or a
\emph{removable corner}, if $\lambda\setminus\{d\}$ is a partition. For $1\le i\le\ell$ let
$v_i=q^{\lambda_i}t^{i-1}$. This is the weight of the cell immediately to the
right of the last cell of row $i$.

\begin{lem}\label{lem:corners}
  Let $\lambda$ be a nonempty partition with $\ell$ parts.
  \begin{enumerate}
    \item[(a)] $MB_\lambda=1-t^\ell-(1-t)\sum_{i=1}^\ell v_i$.
    \item[(b)] $MB_\lambda=1+qt\sum_dw_d-\sum_{d'}w_{d'}$, where $d$ runs over the
      removable cells and $d'$ over the addable cells of $\lambda$.
    \item[(c)] $J_\lambda(x)=(1-x)\prod_d(1-qtxw_d)\big/\prod_{d'}(1-xw_{d'})$
      with $d,d'$ as in (b), and no factor of the numerator equals a factor of the
      denominator.
  \end{enumerate}
  In particular $J_\lambda$ has a simple pole at $x=w_{d'}^{-1}$ for each
  addable cell $d'$ and no other poles, $J_\lambda(0)=1$, and $J_\lambda(x)\to1$
  as $x\to\infty$.
\end{lem}

\begin{proof}
  (a) The cells of row $i$ contribute
  $(1-q)(1-t)\sum_{j=1}^{\lambda_i}q^{j-1}t^{i-1}=(1-t)t^{i-1}(1-q^{\lambda_i})$
  to $MB_\lambda$, and $(1-t)\sum_{i=1}^\ell t^{i-1}=1-t^\ell$.

  (b) Group the rows into maximal blocks $i_1\le i\le i_2$ of rows of equal
  length $c$. The block contributes
  $(1-t)\sum_{i=i_1}^{i_2}q^ct^{i-1}=q^ct^{i_1-1}-q^ct^{i_2}$ to the sum
  in (a). Here $q^ct^{i_1-1}$ is the weight of the addable cell $(i_1,c+1)$, and
  $q^ct^{i_2}$ is $qt$ times the weight of the removable cell $(i_2,c)$. The
  remaining addable cell is $(\ell+1,1)$, of weight $t^\ell$. Every addable and
  every removable cell arises once in this way.

  (c) The formula follows from (b). Distinct cells have distinct weights. If $d$
  is removable, the cell to the right of $d$ is not in $\lambda$, so the cell
  diagonally below and to the right of $d$, of weight $qtw_d$, is not addable.
  Finally $1$ is the weight of $(1,1)\in\lambda$, which is not addable. The
  last assertion holds since $J_\lambda=\cE_x(MB_\lambda)$ is the product of
  the functions $(1-xw)(1-qtxw)/((1-qxw)(1-txw))$ over the weights $w$ of the
  cells of $\lambda$, and each of them tends to $1$ as $x\to\infty$.
\end{proof}

\subsection{Splitting the summands}\label{sec:boundary}
We split $W_\lambda/D_\lambda(x)$ into $\ell(\lambda)$ pieces. For
$1\le r\le\ell(\lambda)$ the $r$th piece is $P_r(\lambda)A_\lambda/D_\lambda(x)$,
where the $P_r(\lambda)$ are the coefficients of a polynomial $N_\lambda(y)$ in the
basis of~\eqref{eq:newton}. Since
$\sum_rP_r(\lambda)=MB_\lambda$ and $W_\lambda=MB_\lambda A_\lambda$, the
pieces sum to $W_\lambda/D_\lambda(x)$. Let $\lambda$ be
nonempty with $\ell$ parts, and put
\[
  N_\lambda(y)=(y;t)_\ell\,(1-t/y)\Bigl(\frac{D_\lambda(qy)}{D_\lambda(y)}-\frac{D_\lambda(qy/t)}{D_\lambda(y/t)}\Bigr).
\]

\begin{lem}\label{lem:boundary}
  Let $\lambda$ be a nonempty partition with $\ell$ parts, and put
  $R_\lambda(y)=\prod_{i=1}^\ell(1-yv_i)$.
  \begin{enumerate}
    \item[(a)] $N_\lambda(y)=(1-t/y)\,R_\lambda(y)-(t^\ell-t/y)\,R_\lambda(y/t)$.
    \item[(b)] $N_\lambda(y)$ is a polynomial in $y$ of degree less than $\ell$
      with constant term $MB_\lambda$.
  \end{enumerate}
\end{lem}

\begin{proof}
  (a) Each row of $\lambda$ telescopes in $D_\lambda(qy)/D_\lambda(y)$, and
  \[
    \frac{D_\lambda(qy)}{D_\lambda(y)}=\prod_{i=1}^\ell\frac{1-yv_i}{1-yt^{i-1}}
    =\frac{R_\lambda(y)}{(y;t)_\ell}.
  \]
  Replacing $y$ by $y/t$, we get
  $D_\lambda(qy/t)/D_\lambda(y/t)=R_\lambda(y/t)/(y/t;t)_\ell$. Finally
  \[
    (1-t/y)\frac{(y;t)_\ell}{(y/t;t)_\ell}=(1-t/y)\frac{1-yt^{\ell-1}}{1-y/t}=t^\ell-t/y.
  \]

  (b) We use (a). The coefficient of $y^{-1}$ is $-tR_\lambda(0)+tR_\lambda(0)=0$.
  If $g$ is the coefficient of $y^\ell$ in $R_\lambda(y)$, the coefficient of
  $y^\ell$ in $N_\lambda$ is $g-t^\ell\cdot t^{-\ell}g=0$. The constant term is
  $\bigl(1+t\sum_iv_i\bigr)-\bigl(t^\ell+\sum_iv_i\bigr)$, which is $MB_\lambda$
  by \Cref{lem:corners}(a).
\end{proof}

The polynomials $(yt^r;t)_{\ell-r}$, $1\le r\le\ell$, have the distinct degrees
$\ell-r$, so they form a basis of the polynomials of degree less than $\ell$. By
\Cref{lem:boundary}(b) there are unique $P_1(\lambda),\ldots,P_\ell(\lambda)$
in $\mathbb Q(q,t)$ with
\begin{equation}\label{eq:newton}
  N_\lambda(y)=\sum_{r=1}^\ell P_r(\lambda)\,(yt^r;t)_{\ell-r}.
\end{equation}
We put $P_r(\lambda)=0$ for $r>\ell$. At $y=0$, \eqref{eq:newton} gives
$\sum_rP_r(\lambda)=MB_\lambda$. Dividing~\eqref{eq:newton} by $(y;t)_\ell$ and
using $(yt^r;t)_{\ell-r}/(y;t)_\ell=1/(y;t)_r$, we get
\begin{equation}\label{eq:boundary}
  \sum_{r=1}^\ell\frac{P_r(\lambda)}{(y;t)_r}
  =(1-t/y)\Bigl(\frac{D_\lambda(qy)}{D_\lambda(y)}-\frac{D_\lambda(qy/t)}{D_\lambda(y/t)}\Bigr).
\end{equation}

\begin{lem}\label{lem:top}
  For a nonempty partition $\lambda$ with $\ell$ parts,
  $P_\ell(\lambda)=(1-t^\ell)\prod_{i=1}^\ell(1-q^{\lambda_i}t^{i-\ell})$.
\end{lem}

\begin{proof}
  At $y=t^{1-\ell}$ the factor $1-yt^{\ell-1}$ of $(yt^r;t)_{\ell-r}$ vanishes
  for $r<\ell$, and $t^\ell-t/y=0$. So~\eqref{eq:newton} and
  \Cref{lem:boundary}(a) give $P_\ell(\lambda)=(1-t^\ell)R_\lambda(t^{1-\ell})$.
\end{proof}

\begin{exam}\label{ex:boundary21}
  For $\lambda=(2,1)$ we have $v=(q^2,qt)$ and
  \[
    N_{(2,1)}(y)=M(1+q+t)-Mq(q+t+qt)\,y.
  \]
  The basis in~\eqref{eq:newton} is $1-ty,\,1$. Hence
  $P_1(\lambda)=Mq(q+t+qt)/t$ and
  $P_2(\lambda)=M(1+q+t)-P_1(\lambda)=M(1+t)(1-q^2/t)$, as \Cref{lem:top}
  asserts.
\end{exam}

We chose $N_\lambda$ for the case $r=1$ of~\eqref{eq:zeros}. Since
$K_{1,j}(x)=1/((1-x)(tx;t)_j)$, \eqref{eq:boundary} at $y=tx$ gives
$\sum_jK_{1,j}(x)P_j(\nu)/D_\nu(qx)=(1-J_\nu(x))/(xD_\nu(x))$, which partial
fractions in $x$ expand into the functions $1/D_\lambda(x)$
(\Cref{lem:psirec}(b) and \Cref{prop:strip}).

\subsection{The recursion for the pieces}\label{sec:mainproof}
For $m,r\ge1$ let
\[
  F_{m,r}(x)=\sum_{\lambda\vdash m}\frac{P_r(\lambda)A_\lambda}{D_\lambda(x)}.
\]
Since $\ell(\lambda)\le m$, we have $F_{m,r}=0$ for $r>m$. By
$\sum_rP_r(\lambda)=MB_\lambda$ and \Cref{lem:hookterms}(a),
\begin{equation}\label{eq:Fsum}
  \sum_{r=1}^mF_{m,r}(x)=\sum_{\lambda\vdash m}\frac{W_\lambda}{D_\lambda(x)}.
\end{equation}
The following proposition is the main step. It says that the $F_{m,r}$ satisfy
the recursion of \Cref{lem:zeros}.

\begin{prop}\label{prop:hookrec}
  Let $m\ge1$. Then $F_{m,m}(x)=t^{\binom m2}/(x;t)_m$, and for $1\le r<m$,
  \[
    F_{m,r}(x)=t^{\binom r2}q^{m-r}\sum_{j=1}^{m-r}K_{r,j}(x)\,F_{m-r,j}(qx).
  \]
\end{prop}

\begin{proof}[Proof of the case $r=m$]
  The only partition of $m$ with at least $m$ parts is $\lambda=(1^m)$. Its
  cells $(i,1)$ have weight $t^{i-1}$, arm $0$ and leg $m-i$. Hence
  \[
    T_\lambda=t^{\binom m2},\qquad \Pi_\lambda=(t;t)_{m-1},\qquad
    H_\lambda=(t;t)_m\prod_{j=0}^{m-1}(1-qt^{-j}).
  \]
  By \Cref{lem:top}, $P_m(\lambda)=(1-t^m)\prod_{j=0}^{m-1}(1-qt^{-j})$. So
  $P_m(\lambda)A_\lambda=t^{\binom m2}$. Since $D_\lambda(x)=(x;t)_m$, the claim
  follows.
\end{proof}

We prove the case $r<m$ in \Cref{sec:proof}. Here we deduce the main theorem.

\begin{proof}[Proof of \Cref{thm:main}]
  We show $C_{m,r}(x)=F_{m,r}(x)$ for $1\le r\le m$ by induction on $m$. For
  $r=m$ this follows from \Cref{lem:zeros} and \Cref{prop:hookrec}. Let
  $r<m$. Then $C_{m,r}$ and $F_{m,r}$ are given by the same expression in terms
  of the functions $C_{m-r,j}$ and $F_{m-r,j}$ with $1\le j\le m-r$, by
  \Cref{lem:zeros} and \Cref{prop:hookrec}. These agree by the induction
  hypothesis, since $m-r<m$. Summing over $r$ and using~\eqref{eq:Fsum} gives
  $C_m(q,t;x)=\sum_{\lambda\vdash m}W_\lambda/D_\lambda(x)$. This completes the
  proof of \Cref{thm:main}.
\end{proof}

\begin{rmk}\label{rmk:macdonald}
  The pieces $F_{m,r}$ are those of Garsia and Haglund. Let
  $\widetilde H_\mu=\widetilde H_\mu[X;q,t]$ be the modified Macdonald
  polynomials (see~\cite{Hag08}), and define symmetric functions $E_{m,r}$ by
  \[
    e_m\Bigl[X\frac{1-z}{1-t}\Bigr]=\sum_{r=1}^m\frac{(z;t)_r}{(t;t)_r}\,E_{m,r}.
  \]
  These are the functions of~\cite[(21)]{DIV21}, introduced in~\cite{GH02}, with
  $q$ and $t$ exchanged. For $\lambda\vdash m$ let $\psi_r(\lambda)$ be the
  coefficient of $\widetilde H_\lambda$ in $E_{m,r}$ divided by its coefficient
  in $e_m$. We claim that $\psi_r(\lambda)=P_r(\lambda)/MB_\lambda$. At $z=t^a$
  we have $(t^a;t)_r/(t;t)_r=\gauss{a+r-1}r_t$, and~\cite[(2.14),
  (2.15)]{GH02}, with $q$ and $t$ exchanged, give for $a\ge1$
  \[
    \sum_r\gauss{a+r-1}r_t\psi_r(\lambda)
    =\frac{(1-t^a)\,h_a[(1-q)B_\lambda]}{MB_\lambda}.
  \]
  Multiply by $y^a$ and sum over $a\ge1$. Since
  $\sum_{a\ge0}h_a[(1-q)B_\lambda]\,y^a=D_\lambda(qy)/D_\lambda(y)$ and
  $\sum_{a\ge1}\gauss{a+r-1}r_ty^a=y/(y;t)_{r+1}$, we get
  \[
    \sum_r\frac{y\,\psi_r(\lambda)}{(y;t)_{r+1}}
    =\frac1{MB_\lambda}\Bigl(\frac{D_\lambda(qy)}{D_\lambda(y)}-\frac{D_\lambda(qty)}{D_\lambda(ty)}\Bigr).
  \]
  Since $1/(ty;t)_r=(1-y)/(y;t)_{r+1}$, \eqref{eq:boundary} at $ty$ gives the
  same identity for the numbers $P_r(\lambda)/MB_\lambda$. The functions
  $y/(y;t)_{r+1}$ are linearly independent, which proves the claim.

  By the claim and \Cref{lem:hookterms}(a), the coefficient of $x^k$ in
  $F_{m,r}(x)$ is $\sum_\lambda\psi_r(\lambda)W_\lambda h_k(w_d:d\in\lambda)$,
  which is $\langle\Delta_{h_k}\nabla E_{m,r},e_m\rangle$: in the identity
  of \Cref{rmk:delta}, the term of $\lambda$ is the coefficient of
  $\widetilde H_\lambda$ in $e_m$ times
  $\langle\Delta_{h_k}\nabla\widetilde H_\lambda,e_m\rangle$. In particular
  $F_{m,r}(0)=\langle\nabla E_{m,r},e_m\rangle$. By
  \Cref{prop:valleys} and the touching version of the generalized shuffle
  theorem~\cite[Theorem~7.1]{DIV21}, the coefficient of $x^k$ in $C_{m,r}(x)$ is
  the same scalar product. Garsia and Haglund state their
  recursion~\cite[(1.9)]{GH02} with $q$ and $t$ exchanged. In our convention,
  and with $r$ for their index $k$, its left side is
  $t^{-r}\langle\nabla E_{m,r},e_m\rangle$ by~\cite[(1.11)]{GH02}, and
  multiplying it by $t^r$ gives the case $x=0$ of \Cref{prop:hookrec}.
\end{rmk}

\section{Partial fractions and vertical strips}\label{sec:strips}

In this section we fix a nonempty partition $\nu$ and expand its contribution
to the right side of \Cref{prop:hookrec} into the functions $1/D_\lambda(x)$,
by induction on $r$ and partial fractions in $x$. For $r\ge1$ put
\[
  \Psi_{\nu,r}(x)=\frac{A_\nu}{D_\nu(qx)}\sum_{j=1}^{\ell(\nu)}K_{r,j}(x)P_j(\nu).
\]
Since $P_j(\nu)=0$ for $j>\ell(\nu)$, the right side of \Cref{prop:hookrec} is
\begin{equation}\label{eq:rhs}
  t^{\binom r2}q^{m-r}\sum_{\nu\vdash m-r}\Psi_{\nu,r}(x).
\end{equation}

\subsection{Partial fractions}
Let $f$ be a rational function of $x$ and $u\ne0$. If $f$ has at most a simple
pole at $x=u^{-1}$, put
\[
  \rho_u(f)=\bigl((1-ux)f(x)\bigr)\big|_{x=u^{-1}}.
\]
If $g$ is regular at $x=u^{-1}$, then $\rho_u(fg)=\rho_u(f)\,g(u^{-1})$. If
$f(x)\to0$ as $x\to\infty$ and all poles of $f$ are simple, at the points
$u^{-1}$ for $u$ in a finite set $\mathcal U$, then
\begin{equation}\label{eq:pf}
  f(x)=\sum_{u\in\mathcal U}\frac{\rho_u(f)}{1-ux}.
\end{equation}
Indeed, the difference of the two sides has no poles and tends to $0$, so it is
zero.

\subsection{A recursion in \texorpdfstring{$r$}{r}}
For a rational function $f(x)$ put
\[
  (\delta_\nu f)(x)=\frac1x\Bigl(f(x)-\frac{D_\nu(qtx)}{D_\nu(qx)}f(tx)\Bigr).
\]

\begin{lem}\label{lem:psirec}
  Let $\nu$ be a nonempty partition.
  \begin{enumerate}
    \item[(a)] For $r\ge2$, $(1-t^{r-1})\Psi_{\nu,r}=\delta_\nu\Psi_{\nu,r-1}$.
    \item[(b)] $\Psi_{\nu,1}(x)=A_\nu\bigl(1-J_\nu(x)\bigr)/\bigl(xD_\nu(x)\bigr)$.
  \end{enumerate}
\end{lem}

\begin{proof}
  (a) Let $j\ge1$ and $a=r+j-1$. Since $(tx;t)_a=(x;t)_a(1-xt^a)/(1-x)$, we have
  $K_{r-1,j}(tx)=K_{r-1,j}(x)(1-x)/(1-xt^a)$, and therefore
  \[
    K_{r-1,j}(x)-K_{r-1,j}(tx)=\frac{x(1-t^a)}{1-xt^a}K_{r-1,j}(x)
    =\frac{x(1-t^a)}{(x;t)_{a+1}}\gauss{a-1}{j}_t.
  \]
  Since $(1-t^a)\gauss{a-1}{j}_t=(1-t^{r-1})\gauss aj_t$, the right side is
  $x(1-t^{r-1})K_{r,j}(x)$. Now multiply by $A_\nu P_j(\nu)/D_\nu(qx)$ and sum
  over $j$. The left side becomes $x$ times $\delta_\nu\Psi_{\nu,r-1}$, and (a)
  follows.

  (b) We have $K_{1,j}(x)=1/((1-x)(tx;t)_j)$. By~\eqref{eq:boundary} for $\nu$
  at $y=tx$,
  \[
    \Psi_{\nu,1}(x)=\frac{A_\nu}{xD_\nu(qx)}\Bigl(\frac{D_\nu(qx)}{D_\nu(x)}-\frac{D_\nu(qtx)}{D_\nu(tx)}\Bigr)
    =\frac{A_\nu}{xD_\nu(x)}\bigl(1-J_\nu(x)\bigr).\qedhere
  \]
\end{proof}

\subsection{Vertical strips}
A \emph{vertical strip} over $\nu$ is a set $S$ of cells not in $\nu$, at most
one in each row, such that $\nu\cup S$ is a partition. We write $\nu+S$ for
this partition. A cell $d\notin S$ \emph{extends} $S$ if $S\cup\{d\}$ is a
vertical strip over $\nu$. An ordering $(d_1,\ldots,d_r)$ of $S$ is
\emph{standard} if $\nu\cup\{d_1,\ldots,d_i\}$ is a partition for each $i$.
Equivalently, standard orderings are standard Young tableaux of the skew shape
$(\nu+S)/\nu$. For example, over $\nu=(1)$ both orderings of $\{(1,2),(2,1)\}$ are standard. Over
$\nu=(1,1)$, the strip $\{(1,2),(2,2)\}$ has only the standard ordering
$((1,2),(2,2))$. For a vertical strip $S$ over $\nu$ put
\[
  J_{\nu,S}(x)=J_\nu(x)\prod_{d\in S}\frac{1-xw_d}{1-xtw_d}.
\]

\begin{lem}\label{lem:Jstrip}
  Let $S$ be a vertical strip over a nonempty partition $\nu$.
  \begin{enumerate}
    \item[(a)] $\delta_\nu\bigl(1/D_{\nu+S}\bigr)=(1-J_{\nu,S})/(xD_{\nu+S})$.
    \item[(b)] The function $(1-J_{\nu,S}(x))/x$ tends to $0$ as $x\to\infty$.
      Its poles are simple and lie exactly at the points $w_d^{-1}$ for the cells $d$
      that extend $S$.
  \end{enumerate}
\end{lem}

\begin{proof}
  (a) Since $D_{\nu+S}(x)=D_\nu(x)\prod_{d\in S}(1-xw_d)$, we have
  \[
    \frac{D_\nu(qtx)}{D_\nu(qx)}\cdot\frac{D_{\nu+S}(x)}{D_{\nu+S}(tx)}
    =\frac{D_\nu(qtx)D_\nu(x)}{D_\nu(qx)D_\nu(tx)}\prod_{d\in S}\frac{1-xw_d}{1-xtw_d}
    =J_{\nu,S}(x).
  \]
  This gives (a).

  (b) Let $\ell_S=\ell(\nu+S)$, and for $i\le\ell(\nu)$ let
  $v_i=q^{\nu_i}t^{i-1}$. A cell of $S$ in a row $i\le\ell(\nu)$ has weight
  $v_i$. The cells of $S$ in the rows $\ell(\nu)+1,\ldots,\ell_S$ have weights
  $t^{\ell(\nu)},\ldots,t^{\ell_S-1}$. By \Cref{lem:corners}(a) for $\nu$,
  \[
    J_{\nu,S}(x)=\cE_x\Bigl(MB_\nu+(1-t)\sum_{d\in S}w_d\Bigr)
    =\cE_x\Bigl(1-t^{\ell_S}-(1-t)\sum_iv_i\Bigr),
  \]
  where $i$ runs over the rows $i\le\ell(\nu)$ that contain no cell of $S$.
  Consider a maximal block of rows of $\nu$ of equal length $c$. In it, the rows
  containing a cell of $S$ come first, so the other rows form an interval
  $i_1\le i\le i_2$, possibly empty. As in the proof of \Cref{lem:corners}(b),
  this interval contributes $q^ct^{i_1-1}-q^ct^{i_2}$ to the sum. Hence
  \[
    J_{\nu,S}(x)=\frac{1-x}{1-xt^{\ell_S}}\prod\frac{1-xq^ct^{i_2}}{1-xq^ct^{i_1-1}},
  \]
  the product over the blocks with a nonempty interval. The cells that extend $S$
  are the cell $(\ell_S+1,1)$, of weight $t^{\ell_S}$, and for each such block
  the cell $(i_1,c+1)$, of weight $q^ct^{i_1-1}$. Indeed, the cell after the end
  of a row $i\le\ell(\nu)$ without a cell of $S$ extends $S$ exactly when $i=1$
  or the row above it is longer in $\nu+S$, that is, when $i=i_1$.

  No factor of the numerator equals a factor of the denominator. The exponents of
  $q$ separate different blocks from each other, and from the factors $1-x$ and
  $1-xt^{\ell_S}$, since $c\ge1$. Within a block, $i_2>i_1-1$. Finally
  $t^{\ell_S}\ne1$. Hence $J_{\nu,S}$ has simple poles exactly at the points
  $w_d^{-1}$ for the cells $d$ that extend $S$. Since $J_{\nu,S}(0)=1$ and
  $J_{\nu,S}$ is bounded at infinity, (b) follows.
\end{proof}

For a vertical strip $S$ over $\nu$ and a cell $d$ that extends $S$, put
\[
  \kappa_{\nu,S}(d)=\rho_{w_d}\Bigl(\frac{1-J_{\nu,S}}{x}\Bigr).
\]
By \Cref{lem:Jstrip}(b) and~\eqref{eq:pf},
\begin{equation}\label{eq:pfstrip}
  \frac{1-J_{\nu,S}(x)}{x}=\sum_d\frac{\kappa_{\nu,S}(d)}{1-xw_d},
\end{equation}
the sum over the cells $d$ that extend $S$. For a standard ordering
$(d_1,\ldots,d_r)$ of $S$ we write $S_i=\{d_1,\ldots,d_i\}$, and we put
\[
  \beta_\nu(S)=\sum_{(d_1,\ldots,d_r)}\ \prod_{i=1}^r\kappa_{\nu,S_{i-1}}(d_i),
\]
the sum over the standard orderings of $S$.

\begin{prop}\label{prop:strip}
  Let $\nu$ be a nonempty partition. For every $r\ge1$,
  \[
    \Psi_{\nu,r}(x)=\frac{A_\nu}{(t;t)_{r-1}}\sum_{S}\frac{\beta_\nu(S)}{D_{\nu+S}(x)},
  \]
  the sum over the vertical strips $S$ over $\nu$ with $r$ cells.
\end{prop}

\begin{proof}
  We argue by induction on $r$. Dividing~\eqref{eq:pfstrip} by $D_{\nu+S}(x)$
  and using $D_{\nu+S}(x)(1-xw_d)=D_{\nu+S\cup\{d\}}(x)$ gives
  \begin{equation}\label{eq:onestep}
    \frac{1-J_{\nu,S}(x)}{xD_{\nu+S}(x)}=\sum_d\frac{\kappa_{\nu,S}(d)}{D_{\nu+S\cup\{d\}}(x)}.
  \end{equation}
  For $r=1$ the proposition is \Cref{lem:psirec}(b) combined
  with~\eqref{eq:onestep} for $S=\varnothing$, since $J_{\nu,\varnothing}=J_\nu$.

  Let $r\ge2$. By \Cref{lem:psirec}(a), the induction hypothesis and the
  linearity of $\delta_\nu$,
  \[
    (1-t^{r-1})\Psi_{\nu,r}=\frac{A_\nu}{(t;t)_{r-2}}\sum_{|S|=r-1}\beta_\nu(S)\,\delta_\nu\bigl(1/D_{\nu+S}\bigr).
  \]
  By \Cref{lem:Jstrip}(a) and~\eqref{eq:onestep}, the term of $S$ is
  $\beta_\nu(S)\sum_d\kappa_{\nu,S}(d)/D_{\nu+S\cup\{d\}}$. The pairs consisting
  of a standard ordering of $S$ and a cell $d$ that extends $S$ are exactly the
  standard orderings of the strips $S\cup\{d\}$ with $r$ cells. Collecting terms by
  $S\cup\{d\}$ gives the proposition.
\end{proof}

\begin{exam}\label{ex:strip1}
  Let $\nu=(1)$. Then $J_\nu(x)=(1-x)(1-qtx)/((1-qx)(1-tx))$ and
  \[
    \frac{1-J_\nu(x)}{x}=\frac{M}{(1-qx)(1-tx)}
    =\frac{Mq}{q-t}\cdot\frac1{1-qx}+\frac{Mt}{t-q}\cdot\frac1{1-tx}.
  \]
  So $\kappa_{\nu,\varnothing}((1,2))=Mq/(q-t)$ and
  $\kappa_{\nu,\varnothing}((2,1))=Mt/(t-q)$. After adding $(1,2)$ we get
  $(1-J_{\nu,\{(1,2)\}})/x=(1-t)/(1-tx)$. After adding $(2,1)$ we get
  \[
    \frac{1-J_{\nu,\{(2,1)\}}(x)}{x}=\frac{(1-t)(1+t-q-qtx)}{(1-qx)(1-t^2x)},
  \]
  whose value under $\rho_q$ is $qM/(q-t^2)$. Hence the strip
  $S=\{(1,2),(2,1)\}$, with $\nu+S=(2,1)$, has
  \[
    \beta_{(1)}(S)=\frac{Mq}{q-t}(1-t)+\frac{Mt}{t-q}\cdot\frac{qM}{q-t^2}
    =\frac{qM(1-t^2)}{q-t^2}.
  \]
\end{exam}

\section{Adding one cell}\label{sec:onecell}

Throughout this section, $\mu$ is a nonempty partition, $d$ is an addable cell
of $\mu$ with weight $u=w_d$, and $\omega=\mu\cup\{d\}$. We compare the
products $H_\mu$ and $H_\omega$ and express
$\kappa_{\mu,\varnothing}(d)=\rho_u((1-J_\mu)/x)$ through $A_\mu/A_\omega$ and
$J_\omega$ (\Cref{prop:onecell}). The proof of \Cref{lem:order} reduces the
coefficients $\kappa_{\nu,S}(d)$ with $S\ne\varnothing$ to this case up to
explicit factors.

For a partition $\lambda$ put $\bB_\lambda=\sum_{e\in\lambda}w_e^{-1}$ and
\[
  \cH_\lambda=\sum_{e\in\lambda}(U_e+V_e),
\]
where $U_e$ and $V_e$ are computed in $\lambda$. Thus
$H_\lambda=\cE_1(\cH_\lambda)$. The map $\iota(f)(q,t)=qtf(q^{-1},t^{-1})$ on
Laurent polynomials is additive, satisfies $\iota(gf)=g(q^{-1},t^{-1})\,\iota(f)$,
and sends $U_e$ to $V_e$ for every cell $e$ of $\lambda$. Also
$\iota(u^{-1}MB_\mu)=uM\bB_\mu$.

\begin{lem}\label{lem:hookchange}
  As Laurent polynomials in $q$ and $t$,
  \[
    \cH_\omega-\cH_\mu=u^{-1}+qtu-M\bigl(1+u^{-1}B_\mu+u\bB_\mu\bigr).
  \]
\end{lem}

\begin{proof}
  Let $d=(i,j)$. Passing from $\mu$ to $\omega$ increases by one the arms of the
  cells $(i,k)$ with $k<j$ and the legs of the cells $(h,j)$ with $h<i$. Nothing
  else changes, except that $d$ contributes $U_d+V_d=t+q$. Let
  $U_{\mathrm{row}}$ and $V_{\mathrm{row}}$ be the sums of $U$ and $V$ over the
  cells $(i,k)$, $k<j$, and $U_{\mathrm{col}}$ and $V_{\mathrm{col}}$ the sums
  over the cells $(h,j)$, $h<i$, all computed in $\mu$. In $\mu$,
  \[
    U_{(i,k)}=q^kt^{\mu'_k}/u\qand V_{(h,j)}=q^{\mu_h}t^h/u.
  \]
  In $\omega$, the monomials $U$ and $V$ of a cell $(i,k)$ are multiplied by
  $q^{-1}$ and $q$, and those of a cell $(h,j)$ by $t$ and $t^{-1}$. Hence
  \begin{equation}\label{eq:change}
    \cH_\omega-\cH_\mu=(q^{-1}-1)U_{\mathrm{row}}+(q-1)V_{\mathrm{row}}
    +(t-1)U_{\mathrm{col}}+(t^{-1}-1)V_{\mathrm{col}}+q+t.
  \end{equation}

  We compute $u^{-1}MB_\mu$ by splitting $\mu$ into its first $j-1$ columns and
  the rest. Column $k<j$ contributes $(1-q)q^{k-1}(1-t^{\mu'_k})$ to $MB_\mu$.
  The cells in the columns $k\ge j$ lie in the rows $h<i$, and row $h$
  contributes $(1-t)t^{h-1}q^{j-1}(1-q^{\mu_h-j+1})$. Divide by
  $u=q^{j-1}t^{i-1}$. The terms without $t^{\mu'_k}$ and $q^{\mu_h-j+1}$ sum to
  $u^{-1}-1$, and the other terms give the sums above. So
  \begin{equation}\label{eq:rowcol}
    u^{-1}MB_\mu=u^{-1}-1-(q^{-1}-1)U_{\mathrm{row}}-(t^{-1}-1)V_{\mathrm{col}}.
  \end{equation}
  Applying $\iota$ to~\eqref{eq:rowcol} gives
  \[
    uM\bB_\mu=qtu-qt-(q-1)V_{\mathrm{row}}-(t-1)U_{\mathrm{col}}.
  \]
  Inserting both identities into~\eqref{eq:change} and using $q+t-1-qt=-M$ gives
  the lemma.
\end{proof}

By \Cref{lem:corners}(c), $J_\mu$ has a simple pole at $x=u^{-1}$, and
$J_\mu(1/(qtu))$ is finite and nonzero. Indeed $qtu$
is the weight of the cell diagonally below and to the right of $d$, which is
not addable since the cell to the right of $d$ is not in $\mu$. Also
$qtu\ne1$, and $qtu\ne qtw_{d''}$ for the removable cells $d''$ of $\mu$.

\begin{lem}\label{lem:hookratio}
  We have
  \[
    \frac{H_\omega}{H_\mu}=\frac{M(1-u^{-1})(1-qtu)}{(1-qt)\,\rho_u(J_\mu)\,J_\mu(1/(qtu))}.
  \]
\end{lem}

\begin{proof}
  Since no monomial $U_e$ or $V_e$ equals $1$, we have
  $H_\omega/H_\mu=\cE_1(\cH_\omega-\cH_\mu)$. Put $L=u^{-1}-1-u^{-1}MB_\mu$.
  Since $\iota(u^{-1}MB_\mu)=uM\bB_\mu$ and $1+qt-M=q+t$, \Cref{lem:hookchange}
  reads $\cH_\omega-\cH_\mu=L+\iota(L)+q+t$, and $\cE_1(q+t)=M$. Let $d'$ run over
  the addable cells and $d''$ over the removable cells of $\mu$. By
  \Cref{lem:corners}(b), the term $d'=d$ cancels the $-1$ in $L$, and
  \[
    L=\sum_{d'\ne d}\frac{w_{d'}}u-\sum_{d''}\frac{qtw_{d''}}u,\qquad
    \iota(L)=\sum_{d'\ne d}\frac{qtu}{w_{d'}}-\sum_{d''}\frac u{w_{d''}}.
  \]
  No monomial here equals $1$. Indeed, distinct cells have distinct weights,
  $qtw_{d''}$ is not the weight of an addable cell (\Cref{lem:corners}(c)), and
  neither is $qtu$, as shown before the lemma. By \Cref{lem:corners}(c),
  $\cE_1(L)=(1-u^{-1})/\rho_u(J_\mu)$.

  For $\iota(L)$, write each factor of \Cref{lem:corners}(c) at $x=1/(qtu)$ in
  the form $1-c=-c(1-c^{-1})$. Since $J_\mu(x)\to1$ as $x\to\infty$, the
  numerator and the denominator in \Cref{lem:corners}(c) have the same leading
  coefficient in $x$, so the factors $-c$ cancel. The factor of $d'=d$ becomes
  $1-qt$, and therefore
  $J_\mu(1/(qtu))=(1-qtu)/\bigl((1-qt)\,\cE_1(\iota(L))\bigr)$. Multiplying the
  values of $\cE_1$ on $L$, $\iota(L)$ and $q+t$ gives the lemma.
\end{proof}

By \Cref{lem:corners}(c), $1/J_\omega$ has a simple pole at $x=(qtu)^{-1}$,
since $d$ is removable in $\omega$.

\begin{prop}\label{prop:onecell}
  We have
  \[
    \frac{A_\mu}{A_\omega}\,\rho_u\Bigl(\frac{1-J_\mu}{x}\Bigr)=(qt-u^{-1})\,\rho_{qtu}\bigl(1/J_\omega\bigr).
  \]
\end{prop}

\begin{proof}
  We express both sides through $J_\mu(1/(qtu))$. On the left,
  $\rho_u((1-J_\mu)/x)=-u\rho_u(J_\mu)$. Since $d\ne(1,1)$, we have
  $A_\omega/A_\mu=u(1-u)H_\mu/H_\omega$. By \Cref{lem:hookratio} and
  $-(1-u^{-1})/(1-u)=u^{-1}$, the left side is
  \[
    \frac{-u\,\rho_u(J_\mu)}{u(1-u)}\cdot\frac{H_\omega}{H_\mu}
    =\frac{M(u^{-1}-qt)}{(1-qt)J_\mu(1/(qtu))}.
  \]
  On the right, $D_\omega(x)=D_\mu(x)(1-ux)$ gives
  \[
    J_\omega(x)=J_\mu(x)\frac{(1-ux)(1-qtux)}{(1-qux)(1-tux)},
  \]
  and hence
  \[
    \rho_{qtu}(1/J_\omega)=\frac{(1-t^{-1})(1-q^{-1})}{(1-q^{-1}t^{-1})J_\mu(1/(qtu))}
    =\frac{-M}{(1-qt)J_\mu(1/(qtu))}.
  \]
  Multiplying by $qt-u^{-1}$ gives the left side.
\end{proof}

\begin{exam}\label{ex:onecell}
  Let $\mu=(1)$ and $d=(1,2)$, so $u=q$ and $\omega=(2)$. By
  \Cref{ex:strip1}, $\rho_q((1-J_\mu)/x)=Mq/(q-t)$. With $A_{(1)}=1/M$ and
  $A_{(2)}=q/((1-t/q)(1-q^2)(1-t))$, the left side of \Cref{prop:onecell} is
  $(1-q^2)(1-t)/q$. On the right,
  $1/J_{(2)}(x)=(1-q^2x)(1-tx)/((1-x)(1-q^2tx))$ gives
  $\rho_{q^2t}(1/J_{(2)})=(1-t^{-1})(1-q^{-2})/(1-q^{-2}t^{-1})$, and the right
  side is $(1-q^2)(1-t)/q$ as well.
\end{exam}

\section{Proof of \texorpdfstring{\Cref{prop:hookrec}}{the recursion for the pieces}}\label{sec:proof}

In this section we prove \Cref{prop:hookrec} for $r<m$. Throughout, $\lambda$
is a nonempty partition with $\ell$ parts, $m=|\lambda|$,
$v_i=q^{\lambda_i}t^{i-1}$ and $p=t^{-1}$. The last cell of row $i$ has weight
$v_i/q$. For $1\le i\le\ell$ we put
\[
  z_i=t^{\ell-1}/v_i=q^{-\lambda_i}t^{\ell-i}.
\]
The $z_i$ are distinct. For $1\le k<\ell$ we have $z_{k+1}=pz_k$ if and only if
$\lambda_{k+1}=\lambda_k$.

For $1\le r<m$ let
\begin{equation}\label{eq:incoming}
  \widetilde P_r(\lambda)=\frac{t^{\binom r2}q^{m-r}}{(t;t)_{r-1}}\sum_{(\nu,S)}\frac{A_\nu\,\beta_\nu(S)}{A_\lambda},
\end{equation}
the sum over the pairs of a partition $\nu\vdash m-r$ (nonempty since $r<m$) and a
vertical strip $S$ over $\nu$ with $\nu+S=\lambda$. By~\eqref{eq:rhs} and
\Cref{prop:strip}, the right side of \Cref{prop:hookrec} is
\[
  \sum_{\lambda\vdash m}\frac{\widetilde P_r(\lambda)A_\lambda}{D_\lambda(x)}.
\]
Since $F_{m,r}(x)=\sum_\lambda P_r(\lambda)A_\lambda/D_\lambda(x)$, it suffices
to show $\widetilde P_r(\lambda)=P_r(\lambda)$ for each $\lambda$. This is
stronger than \Cref{prop:hookrec}, since the functions $1/D_\lambda(x)$ with
$\lambda\vdash m$ can be linearly dependent: for $m=5$ the seven functions are
of the form $g(x)/\prod_d(1-xw_d)$ with $\deg g\le5$, where $d$ runs over the
ten cells of $(5)\cup(2,2)\cup(1^5)$. We compute the term of one
standard ordering in~\eqref{eq:incoming} (\Cref{lem:order,lem:reverse}), sum over
orderings and strips (\Cref{lem:sum}), and compare with $N_\lambda$
(\Cref{prop:incoming}).

A set $I$ of rows of $\lambda$ is \emph{admissible} if removing the last cells
of the rows in $I$ from $\lambda$ leaves a partition, that is, if $k\in I$ and
$\lambda_{k+1}=\lambda_k$ imply $k+1\in I$. The pairs $(\nu,S)$
in~\eqref{eq:incoming} correspond to the admissible sets $I$ with $r$
elements, where $I$ is the set of rows of the cells of $S$.

\subsection{One standard ordering}
The next lemma applies \Cref{prop:onecell} cell by cell.

\begin{lem}\label{lem:order}
  Let $(\nu,S)$ be a pair as in~\eqref{eq:incoming}, let $(d_1,\ldots,d_r)$ be a
  standard ordering of $S$, and put $u_i=w_{d_i}$ and $\mu_i=\nu\cup S_i$. For
  $i\ne i'$ we have $u_i\ne qu_{i'}$ and $u_i\ne qtu_{i'}$, so
  \[
    \chi_{i,i'}=\frac{1-qu_i/u_{i'}}{1-qtu_i/u_{i'}}
  \]
  is defined and nonzero. Then
  \begin{equation}\label{eq:forward}
    \frac{A_\nu}{A_\lambda}\prod_{i=1}^r\kappa_{\nu,S_{i-1}}(d_i)
    =\prod_{i=1}^r\Bigl[(qt-u_i^{-1})\,\rho_{qtu_i}\bigl(1/J_{\mu_i}\bigr)
    \prod_{i'>i}\chi_{i,i'}\Bigr].
  \end{equation}
\end{lem}

\begin{proof}
  We first prove the statement on the $u_i$. The cells $d_i$ and $d_{i'}$ lie in
  different rows, so $u_i\ne qu_{i'}$. If $u_i=qtu_{i'}$, then $d_i$ lies
  diagonally below and to the right of $d_{i'}$. Since $d_{i'}$ is the last cell
  of its row in $\lambda$, the row of $d_i$ would be longer than the row above
  it, which is impossible.

  We have $\mu_0=\nu$ and $\mu_r=\lambda$. Since
  \[
    J_{\mu_{i-1}}(x)=J_\nu(x)\prod_{i'<i}\frac{(1-xu_{i'})(1-qtxu_{i'})}{(1-qxu_{i'})(1-txu_{i'})},
  \]
  we have
  \[
    J_{\nu,S_{i-1}}(x)=J_{\mu_{i-1}}(x)\prod_{i'<i}\frac{1-qxu_{i'}}{1-qtxu_{i'}}.
  \]
  By the statement on the $u_i$, the factors of the product are regular and
  nonzero at $x=u_i^{-1}$. Since $\rho_u((1-f)/x)=-u\rho_u(f)$ when $f$ has a
  simple pole at $x=u^{-1}$, we get
  \[
    \kappa_{\nu,S_{i-1}}(d_i)=\rho_{u_i}\Bigl(\frac{1-J_{\mu_{i-1}}}x\Bigr)
    \prod_{i'<i}\chi_{i',i}.
  \]
  Apply \Cref{prop:onecell} to $\mu=\mu_{i-1}$ and $d=d_i$, multiply over $i$,
  and attach the factor $\chi_{i',i}$ of each pair $i'<i$ to the smaller index.
\end{proof}

The factor $i$ of~\eqref{eq:forward} involves $J_{\mu_i}$. We now rewrite it
through $J_\lambda$, reading~\eqref{eq:forward} as the removal of
$d_r,\ldots,d_1$ from $\lambda$ in this order.

\begin{lem}\label{lem:reverse}
  In the situation of \Cref{lem:order}, let $k_i$ be the row of $d_i$, let $I$ be
  the set of rows of $S$, and let $\mathcal T_i$ be the set of rows of $\lambda$ other than
  $k_{i+1},\ldots,k_r$. Then the factor $i$ of~\eqref{eq:forward} equals
  \[
    t^{-(r-i)}\,qt(1-p)(1-z_{k_i})\prod_{k\in \mathcal T_i\setminus\{k_i\}}\frac{z_k-pz_{k_i}}{z_k-z_{k_i}}.
  \]
  Consequently
  \begin{equation}\label{eq:order}
    \begin{aligned}
      \frac{A_\nu}{A_\lambda}\prod_{i=1}^r\kappa_{\nu,S_{i-1}}(d_i)
      &=t^{-\binom r2}\bigl(qt(1-p)\bigr)^r\prod_{k\in I}(1-z_k)\,\Phi_I(z)\\
      &\qquad\times\prod_{1\le i<i'\le r}\frac{z_{k_i}-pz_{k_{i'}}}{z_{k_i}-z_{k_{i'}}}.
    \end{aligned}
  \end{equation}
\end{lem}

\begin{proof}
  For $i'>i$ put $g_{i'}(x)=t^{-1}(1-txu_{i'})/(1-xu_{i'})$. At
  $x=(qtu_i)^{-1}$ its value is the pair factor
  $(1-qu_i/u_{i'})/(1-qtu_i/u_{i'})$, and by \Cref{lem:order} it is regular
  there. So the factor $i$ of~\eqref{eq:forward} is $(qt-u_i^{-1})$ times
  $\rho_{qtu_i}$ of $(1/J_{\mu_i})\prod_{i'>i}g_{i'}$. Since
  $J_\lambda=J_{\mu_i}\prod_{i'>i}J_{\mu_{i'}}/J_{\mu_{i'-1}}$,
  \[
    \begin{aligned}
      \frac1{J_{\mu_i}}\prod_{i'>i}g_{i'}
      &=\frac1{J_\lambda}\prod_{i'>i}\frac{(1-u_{i'}x)(1-qtu_{i'}x)}{(1-qu_{i'}x)(1-tu_{i'}x)}\,g_{i'}\\
      &=\frac{t^{-(r-i)}}{J_\lambda}\prod_{i'>i}\frac{1-qtu_{i'}x}{1-qu_{i'}x}.
    \end{aligned}
  \]
  By \Cref{lem:corners}(a),
  \[
    \frac1{J_\lambda(x)}=\frac{1-xt^\ell}{1-x}\prod_{k=1}^\ell\frac{1-xv_k}{1-xtv_k}.
  \]
  Since $qu_{i'}=v_{k_{i'}}$, the last product cancels the factors of the rows
  $k_{i+1},\ldots,k_r$. With $qtu_i=tv_{k_i}$, the function above is
  \[
    t^{-(r-i)}\frac{1-xt^\ell}{1-x}\prod_{k\in \mathcal T_i}\frac{1-xv_k}{1-xtv_k},
  \]
  and its value under $\rho_{tv_{k_i}}$ is
  \[
    t^{-(r-i)}\,\frac{1-t^{\ell-1}/v_{k_i}}{1-(tv_{k_i})^{-1}}\,(1-p)
    \prod_{k\in \mathcal T_i\setminus\{k_i\}}\frac{v_{k_i}-pv_k}{v_{k_i}-v_k}.
  \]
  Multiply by $qt-u_i^{-1}=qt(1-(tv_{k_i})^{-1})$ and write $v_k=t^{\ell-1}/z_k$.
  Then $(v_{k_i}-pv_k)/(v_{k_i}-v_k)=(z_k-pz_{k_i})/(z_k-z_{k_i})$, which gives the
  first statement.

  For~\eqref{eq:order}, the rows in $\mathcal T_i\setminus\{k_i\}$ are the rows not in $I$
  and the rows $k_{i'}$ with $i'<i$. The former give $\Phi_I(z)$ after the
  product over $i$, and the latter give the last product, after the renaming of
  $(i',i)$ as $(i,i')$. Finally $\sum_i(r-i)=\binom r2$.
\end{proof}

\subsection{Summing over orderings and strips}
For $1\le r\le\ell$ put
\[
  Q_r(\lambda)=(-1)^rq^mp^{\binom r2}(1-p^{-r})\,G_r(z),
\]
with $G_r$ as in \Cref{lem:subset}.

\begin{lem}\label{lem:sum}
  Let $1\le r<m$. If $r\le\ell$, then $\widetilde P_r(\lambda)=Q_r(\lambda)$. If
  $r>\ell$, then $\widetilde P_r(\lambda)=0$.
\end{lem}

\begin{proof}
  If $r>\ell$ there is no admissible set with $r$ rows. Let $r\le\ell$ and fix an
  admissible set $I=\{k^1<\cdots<k^r\}$ with its pair $(\nu,S)$. We sum the right
  side of~\eqref{eq:order} over all orderings of $S$, standard or not, and show that
  the orderings that are not standard contribute $0$.

  Let $(d_1,\ldots,d_r)$ be an ordering of $S$ that is not standard. Remove
  $d_r,\ldots,d_1$ from $\lambda$ in this order, let $d_i$ be the first cell whose
  removal does not leave a partition, and let $k$ be its row. At that moment row
  $k+1$ has the same length as row $k$. So $\lambda_{k+1}=\lambda_k$, and the last
  cell of row $k+1$ has not been removed. Since $I$ is admissible, $k+1\in I$, so
  $k+1=k_{i'}$ for some $i'<i$. As $z_{k+1}=pz_k$, the factor of the pair
  $(i',i)$ in~\eqref{eq:order} vanishes.

  The orderings of $S$ correspond to the orderings of $I$. Apply
  \Cref{lem:perm} to the variables $z_{k^1},\ldots,z_{k^r}$. It shows that the
  last product of~\eqref{eq:order}, summed over all orderings, is
  $\prod_{j=1}^r(1-p^j)/(1-p)$. So
  \[
    \frac{A_\nu\,\beta_\nu(S)}{A_\lambda}
    =t^{-\binom r2}(qt)^r(p;p)_r\prod_{k\in I}(1-z_k)\,\Phi_I(z).
  \]
  If a set $I$ of $r$ rows is not admissible, there is a row $k\in I$ with
  $k+1\notin I$ and $\lambda_{k+1}=\lambda_k$. Then $\Phi_I(z)$ has the factor
  $z_{k+1}-pz_k=0$. Hence the sum of the last display over the admissible sets $I$
  is the sum over all sets of $r$ rows, which is
  $t^{-\binom r2}(qt)^r(p;p)_rG_r(z)$. By~\eqref{eq:incoming},
  \[
    \widetilde P_r(\lambda)=\frac{q^{m-r}(qt)^r(p;p)_r}{(t;t)_{r-1}}\,G_r(z).
  \]
  Finally $(p;p)_r=(-1)^rt^{-\binom{r+1}2}(t;t)_r$. Hence the coefficient of
  $G_r(z)$ equals $(-1)^rq^mt^{-\binom r2}(1-t^r)$, which is
  $(-1)^rq^mp^{\binom r2}(1-p^{-r})$.
\end{proof}

\begin{exam}\label{ex:repeated}
  Let $\lambda=(2,2)$. Then $z=(t/q^2,1/q^2)$, so $z_2=pz_1$. For $r=2$ the only
  admissible set is $I=\{1,2\}$, with $\nu=(1,1)$ and $S=\{(1,2),(2,2)\}$. The
  ordering $((2,2),(1,2))$ of $S$ is not standard, since $(1,1)\cup\{(2,2)\}$ is
  not a partition. For this ordering, the last product in~\eqref{eq:order} is
  $(z_2-pz_1)/(z_2-z_1)=0$, and its denominator $z_2-z_1=(1-t)/q^2$ is not zero.
  For $r=1$ the set $I=\{1\}$ is not admissible, and
  $\Phi_{\{1\}}(z)=(z_2-pz_1)/(z_2-z_1)=0$.
\end{exam}

\begin{exam}\label{ex:sum21}
  Let $\lambda=(2,1)$ and $r=2$. Then $z=(t/q^2,1/q)$, $G_2(z)=(1-z_1)(1-z_2)$,
  and \Cref{lem:sum} gives
  \[
    \widetilde P_2(\lambda)=q^3t^{-1}(1-t^2)(1-t/q^2)(1-1/q)=M(1+t)(1-q^2/t),
  \]
  which is $P_2(\lambda)$ by \Cref{ex:boundary21}. The same value follows
  from~\eqref{eq:incoming} and \Cref{ex:strip1}, since
  $(\nu,S)=((1),\{(1,2),(2,1)\})$ is the only pair.
\end{exam}

\subsection{Comparison with the polynomial \texorpdfstring{$N_\lambda$}{N}}
The last step identifies the $Q_r(\lambda)$ with the coefficients
in~\eqref{eq:newton}.

\begin{prop}\label{prop:incoming}
  For every nonempty partition $\lambda$ and $1\le r\le\ell(\lambda)$,
  $Q_r(\lambda)=P_r(\lambda)$.
\end{prop}

\begin{proof}
  By the uniqueness of the coefficients in~\eqref{eq:newton}, it suffices to show
  \begin{equation}\label{eq:compare}
    \sum_{r=1}^\ell Q_r(\lambda)\,(yt^r;t)_{\ell-r}=N_\lambda(y).
  \end{equation}
  Put $\bar y=yt^{\ell-1}$, so that $(yt^r;t)_{\ell-r}=(\bar y;p)_{\ell-r}$. Since
  $1-yv_i=-q^{\lambda_i}t^{i-\ell}(\bar y-z_i)$ and $\sum_i(\ell-i)=\binom\ell2$, we
  have $R_\lambda(y)=(-1)^\ell q^mp^{\binom\ell2}\prod_i(\bar y-z_i)$. Replacing $y$
  by $y/t$ replaces $\bar y$ by $p\bar y$, and $t/y=p^{-\ell}\bar y^{-1}$. By
  \Cref{lem:boundary}(a),
  \[
    \begin{aligned}
      \frac{N_\lambda(y)}{q^m}=(-1)^\ell p^{\binom\ell2}\Bigl[&(1-p^{-\ell}\bar y^{-1})\prod_i(\bar y-z_i)\\
      &-(p^{-\ell}-p^{-\ell}\bar y^{-1})\prod_i(p\bar y-z_i)\Bigr].
    \end{aligned}
  \]
  We prove~\eqref{eq:compare}, divided by $q^m$, for independent variables
  $z_1,\ldots,z_\ell$, $p$ and $\bar y$, and then substitute. Put
  $c_r=(-1)^rp^{\binom r2}G_r(z)$ and $b_r(\bar y)=(\bar y;p)_{\ell-r}$, so that
  $Q_r(\lambda)/q^m=(1-p^{-r})c_r$, and let $f(\bar y)=\sum_{r=0}^\ell c_rb_r(\bar y)$ be the
  left side of~\eqref{eq:subset} with $\bar y$ in place of $y$. Since
  $(1-\bar y)b_r(p\bar y)=(\bar y;p)_{\ell-r+1}=(1-p^{\ell-r}\bar y)b_r(\bar y)$,
  \[
    \sum_{r=0}^\ell(1-p^{-r})c_rb_r(\bar y)
    =(1-p^{-\ell}\bar y^{-1})f(\bar y)+p^{-\ell}\bar y^{-1}(1-\bar y)f(p\bar y).
  \]
  The term $r=0$ on the left is zero. By \Cref{lem:subset},
  $f(\bar y)=(-1)^\ell p^{\binom\ell2}\prod_i(\bar y-z_i)$. Since
  $p^{-\ell}\bar y^{-1}(1-\bar y)=-(p^{-\ell}-p^{-\ell}\bar y^{-1})$, the right side is the
  expression for $N_\lambda(y)/q^m$ above.
\end{proof}

\begin{proof}[Proof of \Cref{prop:hookrec} for $r<m$]
  Let $\lambda\vdash m$. If $r>\ell(\lambda)$, then \Cref{lem:sum} gives
  $\widetilde P_r(\lambda)=0$, and $P_r(\lambda)=0$ by definition. Otherwise
  $\widetilde P_r(\lambda)=Q_r(\lambda)=P_r(\lambda)$ by \Cref{lem:sum} and
  \Cref{prop:incoming}. Hence the right side of \Cref{prop:hookrec}, which is
  $\sum_\lambda\widetilde P_r(\lambda)A_\lambda/D_\lambda(x)$, equals $F_{m,r}(x)$.
\end{proof}

\section{Zero valleys and selected corners}\label{sec:valleys}

This section constructs the bijection used in \Cref{rmk:delta} and describes the
paths with zero valleys by partitions with selected corners. It uses only
\Cref{lem:height}.

Let $a=(a_1,\ldots,a_N)$ be an area word. A \emph{valley} of $a$ is an index
$i\ge2$ with $a_i\le a_{i-1}$, that is, a north step that follows an east step
as in~\cite[Definition~4.1]{DIV19}. For a set $Z$ of valleys of $a$, whose elements we call \emph{zero valleys}, put
\[
  \dinv(a,Z)=\#\{i<j:a_i=a_j,\ j\notin Z\}+\#\{i<j:a_i=a_j+1,\ i\notin Z\}.
\]
This is the $\dinv$ of~\cite[Definition~4.4]{DIV19} for the path whose valleys
in $Z$ are labelled zero and which has no other decorations. We say that the
letter $a_i$ lies in $Z$ if $i\in Z$, and outside $Z$ otherwise.

Expand each factor $1/(1-xq^ht^j)$ on the left side of~\eqref{eq:main} as a
geometric series. The coefficient of $x^k$ in $C_n(q,t;x)$ becomes the
generating function of the pairs $(\gamma,c)$, where $\gamma\in\Dyck_n$ and
$c=(c_{h,j})$ is a family of nonnegative integers with $\sum c_{h,j}=k$,
indexed by $h\ge0$ and $0\le j<\alpha_h(\gamma)+\alpha_{h+1}(\gamma)$. The
weight of $(\gamma,c)$ is
$q^{\area(\gamma)+\sum hc_{h,j}}t^{\dinv(\gamma)+\sum jc_{h,j}}$. The pairs
with $\alpha_0(\gamma)=r$ give the coefficient of $x^k$ in $C_{n,r}(x)$.

\begin{prop}\label{prop:valleys}
  Let $n\ge1$ and $k\ge0$. There is a bijection $(a,Z)\mapsto(\gamma,c)$ from the
  pairs of an area word $a$ of length $n+k$ and a set $Z$ of $k$ valleys of $a$
  to the pairs $(\gamma,c)$ above, such that
  \[
    \sum_ia_i=\area(\gamma)+\sum_{h,j}hc_{h,j},\qquad
    \dinv(a,Z)=\dinv(\gamma)+\sum_{h,j}jc_{h,j},
  \]
  and the number of indices $i\notin Z$ with $a_i=0$ equals $\alpha_0(\gamma)$.
\end{prop}

\begin{proof}
  Let $s$ be the largest letter of $a$, and let $\alpha_h$ and $k_h$ be the
  numbers of indices $i\notin Z$ and $i\in Z$ with $a_i=h$. The first index $i$
  with $a_i=h$ is not a valley, since $i=1$ or $a_i=a_{i-1}+1$. So $\alpha_h>0$ for
  $h\le s$. For $0\le h\le s$, restrict $a$ to the indices $i$ with $a_i=h$, or
  with $a_i=h+1$ and $i\notin Z$. Write $0$, $\bar0$ and $1$ for a letter
  $h$ outside $Z$, a letter $h$ in $Z$ and a letter $h+1$ outside $Z$, and delete the first letter, which is
  a $0$. Call the result $u_h$. It has $\alpha_h-1$ letters $0$, $k_h$ letters
  $\bar0$ and $\alpha_{h+1}$ letters $1$.

  We claim that $(a,Z)\mapsto(u_0,\ldots,u_s)$ is a bijection onto the families
  of words in $0,\bar0,1$ in which $u_h$ has $\alpha_h-1$ letters $0$ and
  $\alpha_{h+1}$ letters $1$ for a composition $(\alpha_0,\ldots,\alpha_s)$ with
  positive parts, where $\alpha_{s+1}=0$. Let $a^{(h)}$ be the restriction of
  $(a,Z)$ to the indices $i$ with $a_i\le h$. Let $a_j=h+1$, and let $i<j$ be the
  largest index with $a_i\le h+1$. As in the proof of \Cref{lem:height}, either
  $a_i=h+1$, or $i=j-1$ and $a_i=h$. If $j\in Z$, then $a_{j-1}\ge h+1$, so
  $a_i=h+1$. Hence, in $a^{(h+1)}$, every letter $h+1$ in $Z$ immediately follows
  a letter $h+1$, and every maximal run of letters $h+1$ begins with a letter
  outside $Z$ that immediately follows a letter $h$. So $a^{(h+1)}$ is obtained from
  $a^{(h)}$ in two steps. First, immediately after the $g$th letter $h$, insert
  as letters $h+1$ outside $Z$ the run of letters $1$ that follows the $g$th letter
  $0$ or $\bar0$ of $0u_h$. Then, immediately after the $g$th letter $h+1$
  outside $Z$, insert as letters $h+1$ in $Z$ the run of letters $\bar0$ that follows
  the $g$th letter $0$ of $0u_{h+1}$ with its letters $1$ deleted. Since
  $a^{(0)}$ is $0u_0$ with its letters $1$ deleted, this recovers $(a,Z)$.

  Conversely, perform these insertions on any family of the stated form. By
  induction on $h$, each $a^{(h+1)}$ is an area word whose letters in $Z$ are at
  valleys. Indeed, an inserted letter $h+1$ follows a letter $h$ or $h+1$, and
  it is at least as large as every letter present before, so the earlier valleys
  remain valleys. A letter $h+1$ in $Z$ is inserted after a letter $h+1$. The
  words $u_h$ of the result are the given ones. This proves the claim.

  A pair $i<j$ contributes to $\dinv(a,Z)$ if $a_i=a_j=h$ and $j\notin Z$, or if
  $a_i=h+1$, $a_j=h$ and $i\notin Z$. In the restriction to the letters $h$ and
  the letters $h+1$ outside $Z$, these are the pairs of two letters $0$ and the pairs of
  $\bar0$ before $0$, $1$ before $0$ and $1$ before $\bar0$. For a total order
  on the letters, let $\inv_>$ count the pairs of a larger letter before a
  smaller one. The deleted first letter precedes all others and is the smallest,
  so
  \[
    \dinv(a,Z)=\sum_h\binom{\alpha_h}2+\sum_h\inv_{1>\bar0>0}(u_h).
  \]

  To make $\bar0$ the largest letter, let $u_h'$ be obtained from $u_h$ by
  reversing the subsequence of letters $1$
  and $\bar0$, with the letters $0$ kept in place. This does not change the
  number of pairs of a letter $1$ or $\bar0$ before a letter $0$, and it
  exchanges the pairs of $1$ before $\bar0$ with the pairs of $\bar0$ before
  $1$. So $\inv_{1>\bar0>0}(u_h)=\inv_{\bar0>1>0}(u_h')$. Let $\pi_h$ be $u_h'$
  with its letters $\bar0$ deleted, and let $c_{h,j}$ be the number of letters
  $\bar0$ in $u_h'$ followed by exactly $j$ letters $0$ or $1$. Then
  $0\le j<\alpha_h+\alpha_{h+1}$, $\sum_jc_{h,j}=k_h$ and
  \[
    \inv_{\bar0>1>0}(u_h')=\inv(\pi_h)+\sum_jj\,c_{h,j}.
  \]
  Since $|Z|=k$, we have $\sum_h\alpha_h=n$. By \Cref{lem:height},
  $(\alpha_0,\ldots,\alpha_s;\pi_0,\ldots,\pi_s)$ is the height data of a unique
  $\gamma\in\Dyck_n$. We map
  $(a,Z)$ to $(\gamma,c)$.

  Each step can be reversed. Inserting $c_{h,j}$ letters $\bar0$ into $\pi_h$ at
  the position followed by $j$ letters recovers $u_h'$, reversing the letters $1$
  and $\bar0$ again recovers $u_h$, and the claim recovers $(a,Z)$. Hence the map
  is a bijection. Since $\sum_ia_i=\sum_hh(\alpha_h+k_h)$, the two identities
  follow from \Cref{lem:height}. The number of letters $0$ outside $Z$ is
  $\alpha_0=\alpha_0(\gamma)$.
\end{proof}

Hence the coefficient of $x^k$ in $C_{n,r}(x)$ is the sum of
$q^{\sum_ia_i}t^{\dinv(a,Z)}$ over the pairs $(a,Z)$ with exactly $r$ letters $0$
outside $Z$. With $q$ and $t$ exchanged, this is the left side
of~\cite[Theorem~4.7]{DIV19} for $k$ zero valleys and no decorated rises or
decorated peaks.

\begin{figure}[htbp]
  \centering
  \begin{tikzpicture}[scale=0.45]
    \begin{scope}[shift={(0.0,0.0)}]
      \draw[black!25,very thin] (0,0) grid (7,7);
      \draw[black!45,dashed] (0,0) -- (7,7);
      \draw[very thick] (0,0) -- (0,1) -- (0,2) -- (2,2) -- (2,3) -- (3,3) -- (3,4) -- (3,5) -- (5,5) -- (5,6) -- (6,6) -- (6,7) -- (7,7);
      \node[font=\scriptsize,anchor=east] at (-0.1,0.5) {$0$};
      \node[font=\scriptsize,anchor=east] at (-0.1,1.5) {$1$};
      \node[font=\scriptsize,anchor=east] at (-0.1,2.5) {$0$};
      \node[font=\scriptsize,anchor=east] at (-0.1,3.5) {$0$};
      \node[font=\scriptsize,anchor=east] at (-0.1,4.5) {$1$};
      \node[font=\scriptsize,anchor=east] at (-0.1,5.5) {$0$};
      \node[font=\scriptsize,anchor=east] at (-0.1,6.5) {$0$};
      \node[font=\scriptsize,fill=white,inner sep=0.6pt] at (3.5,3.5) {$0$};
      \node[font=\scriptsize,fill=white,inner sep=0.6pt] at (6.5,6.5) {$0$};
    \end{scope}
  \end{tikzpicture}
  \caption{The path with area word $0100100$. Its valleys are $3$, $4$, $6$ and $7$, and the north steps of the zero valleys $Z=\{4,7\}$ are labelled $0$.}\label{fig:valleys}
\end{figure}
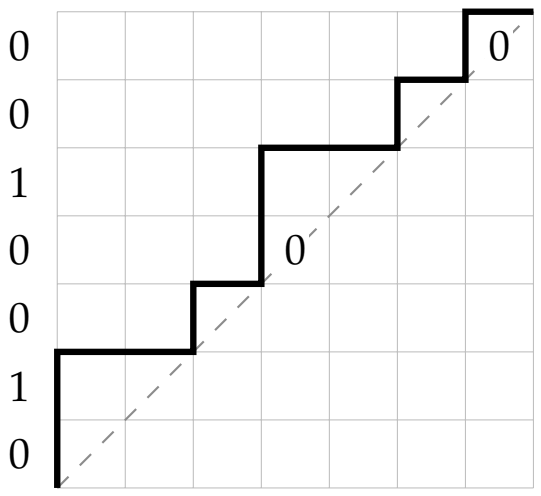

\begin{exam}\label{ex:valleys}
  Let $a=0100100$ and $Z=\{4,7\}$ (\Cref{fig:valleys}). Then $(\alpha_0,\alpha_1)=(3,2)$,
  $u_0=10\bar010\bar0$ and $u_1=0$. Reversing gives
  $u_0'=\bar001\bar001$, so $\pi_0=0101$, $\pi_1=0$ and
  $c_{0,4}=c_{0,2}=1$. Hence $\gamma=00101$, with $\area(\gamma)=2$ and
  $\dinv(\gamma)=5$. This agrees with \Cref{prop:valleys}, since $\sum_ia_i=2$
  and $\dinv(a,Z)=11=5+4+2$. Conversely, inserting $\bar0$ into $\pi_0$ before
  the last four and before the last two letters gives back $u_0'$, and reversing
  gives back $u_0$. Then $a^{(0)}=00\bar00\bar0$, and inserting a letter $1$
  after its first and third letters gives back $(a,Z)$.
\end{exam}

\begin{cor}\label{cor:qt1}
  For $n\ge1$ and $k\ge0$, the coefficient of $x^k$ in $C_n(1,1;x)$ is
  \[
    \frac1n\binom{n+k-1}k\binom{2n+k}{n-1}.
  \]
\end{cor}

\begin{proof}
  By \Cref{prop:valleys}, the coefficient is the number of pairs $(a,Z)$ of an
  area word $a$ of length $N=n+k$ and a set $Z$ of $k$ valleys of $a$. The area
  words of length $N$ with $v$ valleys are the Dyck paths with $v+1$ peaks, and
  their number is the Narayana number $\frac1N\binom N{v+1}\binom Nv$. Since
  $\binom Nv\binom vk=\binom Nk\binom{N-k}{v-k}$, the Vandermonde identity gives
  \[
    \sum_v\frac1N\binom N{v+1}\binom Nv\binom vk=\frac1N\binom Nk\binom{2N-k}{N-k-1},
  \]
  which is the stated number, since $\frac1N\binom Nk=\frac1n\binom{n+k-1}k$.
\end{proof}

\begin{rmk}\label{rmk:slots}
  The pairs $(a,Z)$ can also be grouped by the word
  $\eta=(\eta_1,\ldots,\eta_n)$ of the letters of $a$ outside $Z$, which lies in
  $\Dyck_n$ since deleting valleys of an area word leaves an area word. Put
  $\eta_{n+1}=0$. The letters in $Z$ between $\eta_i$ and $\eta_{i+1}$ form a
  weakly decreasing block with letters between $\max(0,\eta_{i+1}-1)$ and
  $\eta_i$, two letters in $Z$ form no pair counted by $\dinv(a,Z)$, and a
  letter $h$ in this block adds
  $b_i(h)=\#\{j\le i:\eta_j=h+1\}+\#\{j>i:\eta_j=h\}$ to $\dinv(a,Z)$. Hence
  \[
    C_{n,r}(x)=\sum_\eta q^{\area(\eta)}t^{\dinv(\eta)}
    \prod_{i=1}^n\ \prod_{h=\max(0,\eta_{i+1}-1)}^{\eta_i}\frac1{1-xq^ht^{b_i(h)}},
  \]
  the sum over the words $\eta\in\Dyck_n$ with $r$ letters $0$. This expansion
  and~\eqref{eq:main} agree after summing over the words with given numbers
  $\alpha_h$, since the bijection $(a,Z)\mapsto(\gamma,c)$ in the proof of
  \Cref{prop:valleys} satisfies $\alpha_h(\gamma)=\alpha_h(\eta)$ for all $h$.
  They do not agree word by word. For instance, the words $001$ and $010$ give
  \[
    \frac{qt}{(1-x)(1-qx)(1-tx)^2}\qquad\text{and}\qquad
    \frac{qt^2}{(1-qx)(1-tx)^2(1-t^2x)},
  \]
  whose sum $qt(1+t)/((x;t)_3(1-qx))$ is the sum of their terms
  in~\eqref{eq:main}, while neither is equal to its own term.
\end{rmk}

\subsection{Selected corners}\label{sec:corners}
Let $N\ge1$ and $\mathrm{St}_N=\{(i,j):i,j\ge1,\ i+j\le N\}$. For an area word
$a$ of length $N$ let $\lambda(a)$ be the partition $(\lambda_1,\ldots,\lambda_N)$ with
\[
  \lambda_i=N-i-a_{N+1-i}.
\]
The conditions $a_1=0$ and $a_{j+1}\le a_j+1$ say that $\lambda_N=0$ and
$\lambda_i\ge\lambda_{i+1}$, and $a_j\ge0$ says that $\lambda_i\le N-i$. So
$a\mapsto\lambda(a)$ is a bijection from the area words of length $N$ to the
partitions whose diagrams are contained in $\mathrm{St}_N$. The diagram of
$\lambda(a)$ consists of the cells above the path of $a$, and
$|\mathrm{St}_N\setminus\lambda(a)|=\sum_ja_j$. Row $i$ corresponds to the
letter $a_{i^*}$ with $i^*=N+1-i$, and $i+\lambda_i=N-a_{i^*}$.

Recall that a cell $d$ of a partition $\lambda$ is \emph{eligible} in
$\lambda$ if its arm minus its leg in $\lambda$ is $0$ or $1$. Let
$\mathcal G(\lambda)$ be the set of these cells. Haiman described $\dinv(a)$
as the number of eligible cells of $\lambda(a)$ (see~\cite[Chapter~3]{Hag08}).
The following lemma refines this description by rows.

\begin{lem}\label{lem:rowelig}
  Let $a$ be an area word of length $N$, $1\le i\le N$ and $i^*=N+1-i$. For
  $\varepsilon\in\{0,1\}$, the number of cells in row $i$ of $\lambda(a)$ whose
  arm minus leg is $\varepsilon$ equals $\#\{j<i^*:a_j=a_{i^*}+\varepsilon\}$. In
  particular $|\mathcal G(\lambda(a))|=\dinv(a)$.
\end{lem}

\begin{proof}
  Let $\lambda_{i'}$ and $\lambda'_j$ be the row and column lengths of
  $\lambda=\lambda(a)$, with $\lambda_0=\infty$. Put $L=\lambda_i$ and
  $e=i+L-\varepsilon$, so that $e\le N$. The cell $(i,j)$ with $j\le L$ has arm
  minus leg $(i+L)-(j+\lambda'_j)$, so we count the $j\le L$ with
  $j+\lambda'_j=e$. These are the columns whose last cell lies on the
  antidiagonal $\{(i',j'):i'+j'=e\}$, and a telescoping sum compares them with
  the rows $i'$ with $i'+\lambda_{i'}=e$. Write $[P]$ for $1$ if $P$ holds and $0$ otherwise. For
  $0\le b\le L$ put $f_b=[\lambda_{e-b}\ge b]$, and for $0\le b<L$ put
  $g_b=[\lambda_{e-b}\ge b+1]$. Then $f_{b+1}-g_b=[\lambda'_{b+1}=e-b-1]$ and
  $f_b-g_b=[\lambda_{e-b}=b]$. Since $f_0=f_L=1$,
  \[
    \begin{aligned}
      \#\{j\le L:j+\lambda'_j=e\}&=\sum_{b<L}(f_{b+1}-g_b)=\sum_{b<L}(f_b-g_b)\\
      &=\#\{i':e-L<i'\le e,\ i'+\lambda_{i'}=e\}.
    \end{aligned}
  \]
  The rows in this range satisfy $i'>e-L=i-\varepsilon$, and the row $i'=i$ has
  $i+\lambda_i=e+\varepsilon\ne e$ when $\varepsilon=1$. Conversely every row
  $i'>i$ with $i'+\lambda_{i'}=e$ satisfies $i'\le e$. So the count is
  $\#\{i'>i:i'+\lambda_{i'}=e\}$. Since $i'+\lambda_{i'}=N-a_{N+1-i'}$, the rows
  $i'>i$ with $i'+\lambda_{i'}=e$ correspond to the indices $j=N+1-i'<i^*$ with
  $a_j=a_{i^*}+\varepsilon$. Summing over $i$ and $\varepsilon$ gives
  $\dinv(a)$.
\end{proof}

The last cell of row $i$ is a removable corner of $\lambda(a)$ if and only if
$\lambda_i>\lambda_{i+1}$, that is, $i^*\ge2$ and $a_{i^*}\le a_{i^*-1}$. So
the removable corners of $\lambda(a)$ correspond to the valleys of $a$.
Distinct removable corners lie in distinct rows and columns, so for a set $S$
of removable corners every $\lambda(a)\setminus U$ with $U\subseteq S$ is a
partition. For such
a set $S$ put
\[
  \mathcal G_S(\lambda)=\bigcap_{U\subseteq S}\mathcal G(\lambda\setminus U).
\]

\begin{prop}\label{prop:corners}
  Let $a$ be an area word of length $N$, let $Z$ be a set of valleys of $a$, and
  let $S$ be the corresponding set of removable corners of $\lambda=\lambda(a)$.
  Then $|\mathcal G_S(\lambda)|=\dinv(a,Z)$.
\end{prop}

\begin{proof}
  Since $\mathcal G(\lambda\setminus S)\subseteq\lambda\setminus S$, every cell of
  $\mathcal G_S(\lambda)$ lies in $\lambda\setminus S$. Let $d\in\lambda\setminus S$, and let
  $\delta$ be its arm minus leg in $\lambda$. Its row contains at most one cell of $S$,
  and so does its column. Deleting the cell of $S$ in its row lowers its arm by
  $1$, and deleting the cell of $S$ in its column lowers its leg by $1$. So $d$
  is eligible in every $\lambda\setminus U$ if and only if $\delta\in\{0,1\}$ when
  neither cell exists, $\delta=1$ when only the row cell exists, $\delta=0$ when
  only the column cell exists, and never when both exist. Hence
  $\mathcal G_S(\lambda)$ is $\mathcal G(\lambda)$ minus the union of the sets $Y_e$, $e\in S$, where $Y_e$
  consists of the cells in the row of $e$ with $\delta=0$, among them $e$, and
  the cells in the column of $e$ with $\delta=1$. These sets are disjoint: a
  cell in $Y_e\cap Y_{e'}$ with $e\ne e'$ lies in the row of one of them and in
  the column of the other, so $\delta$ would be both $0$ and $1$.

  Let $e$ be the last cell of row $i$, and $i^*=N+1-i$. By \Cref{lem:rowelig},
  the row part of $Y_e$ has $\#\{j<i^*:a_j=a_{i^*}\}$ cells. The column of $e$
  has $i$ cells, and a cell $(i',\lambda_i)$ with $i'<i$ has arm minus leg
  \[
    (\lambda_{i'}-\lambda_i)-(i-i')=(i'+\lambda_{i'})-(i+\lambda_i)=a_{i^*}-a_j,
  \]
  where $j=N+1-i'>i^*$. So the column part of $Y_e$ has
  $\#\{j>i^*:a_j=a_{i^*}-1\}$ cells. Thus $Y_e$ corresponds to the pairs counted
  by $\dinv(a)$ whose later letter is $i^*$ and whose letters are equal, or whose
  earlier letter is $i^*$ and is the larger one. These are the pairs that
  $\dinv(a,Z)$ omits because of $i^*\in Z$. Since
  $|\mathcal G(\lambda)|=\dinv(a)$ by \Cref{lem:rowelig}, the claim follows.
\end{proof}

\begin{cor}\label{cor:corners}
  Let $n\ge1$, $k\ge0$ and $N=n+k$. The coefficient of $x^k$ in $C_n(q,t;x)$ is
  \[
    \sum_{(\lambda,S)}q^{|\mathrm{St}_N\setminus\lambda|}\,t^{|\mathcal G_S(\lambda)|},
  \]
  the sum over the partitions $\lambda$ whose diagrams are contained in
  $\mathrm{St}_N$ and the sets $S$ of $k$ removable corners of $\lambda$.
\end{cor}

\begin{proof}
  Combine \Cref{prop:valleys} with \Cref{prop:corners}, and use
  $|\mathrm{St}_N\setminus\lambda(a)|=\sum_ja_j$.
\end{proof}

\begin{exam}\label{ex:corners}
  Let $N=4$ and $a=0111$, so that $\lambda(a)=(2,1)$. Its corners $(1,2)$ and
  $(2,1)$ correspond to the valleys $4$ and $3$. For $S=\{(2,1)\}$ the partitions
  $\lambda\setminus U$ are $(2,1)$ and $(2)$, and the cells eligible in both are
  $(1,1)$ and $(1,2)$. This agrees with $\dinv(a,\{3\})=2$, and the weight is
  $q^3t^2$.
  For $S=\{(1,2),(2,1)\}$ the cell $(1,1)$ is eligible in $(2,1)$, $(2)$ and
  $(1)$, but not in $(1,1)$. No cell is eligible in all four partitions, and
  $\dinv(a,\{3,4\})=0$.
\end{exam}

\section*{Declaration of AI use}
The authors used AI tools to compute examples, to develop ideas further and
to assist with the writing. The authors take full responsibility for the
content of this paper.

\bibliographystyle{amsalpha}
\bibliography{references}

\end{document}